\documentclass[11pt,twoside]{article} %
\usepackage{amsmath,amssymb,amsthm}
\usepackage{hyperref}
\hypersetup{
	colorlinks,
	citecolor=black,
	filecolor=black,
	linkcolor=black,
	urlcolor=black}

\makeatletter
\newcommand*{\mint}[1]{%
	\mint@l{#1}{}%
}
\newcommand*{\mint@l}[2]{%
	\@ifnextchar\limits{%
		\mint@l{#1}%
	}{%
		\@ifnextchar\nolimits{%
			\mint@l{#1}%
		}{%
			\@ifnextchar\displaylimits{%
				\mint@l{#1}%
			}{%
				\mint@s{#2}{#1}%
			}%
		}%
	}%
}
\newcommand*{\mint@s}[2]{%
	\@ifnextchar_{%
		\mint@sub{#1}{#2}%
	}{%
		\@ifnextchar^{%
			\mint@sup{#1}{#2}%
		}{%
			\mint@{#1}{#2}{}{}%
		}%
	}%
}
\def\mint@sub#1#2_#3{%
	\@ifnextchar^{%
		\mint@sub@sup{#1}{#2}{#3}%
	}{%
		\mint@{#1}{#2}{#3}{}%
	}%
}
\def\mint@sup#1#2^#3{%
	\@ifnextchar_{%
		\mint@sup@sub{#1}{#2}{#3}%
	}{%
		\mint@{#1}{#2}{}{#3}%
	}%
}
\def\mint@sub@sup#1#2#3^#4{%
	\mint@{#1}{#2}{#3}{#4}%
}
\def\mint@sup@sub#1#2#3_#4{%
	\mint@{#1}{#2}{#4}{#3}%
}
\newcommand*{\mint@}[4]{%
	\mathop{}%
	\mkern-\thinmuskip
	\mathchoice{%
		\mint@@{#1}{#2}{#3}{#4}%
		\displaystyle\textstyle\scriptstyle
	}{%
		\mint@@{#1}{#2}{#3}{#4}%
		\textstyle\scriptstyle\scriptstyle
	}{%
		\mint@@{#1}{#2}{#3}{#4}%
		\scriptstyle\scriptscriptstyle\scriptscriptstyle
	}{%
		\mint@@{#1}{#2}{#3}{#4}%
		\scriptscriptstyle\scriptscriptstyle\scriptscriptstyle
	}%
	\mkern-\thinmuskip
	\int#1%
	\ifx\\#3\\\else_{#3}\fi
	\ifx\\#4\\\else^{#4}\fi
}
\newcommand*{\mint@@}[7]{%
	\begingroup
	\sbox0{$#5\int\m@th$}%
	\sbox2{$#5\int_{}\m@th$}%
	\dimen2=\wd0 %
	\let\mint@limits=#1\relax
	\ifx\mint@limits\relax
	\sbox4{$#5\int_{\kern1sp}^{\kern1sp}\m@th$}%
	\ifdim\wd4>\wd2 %
	\let\mint@limits=\nolimits
	\else
	\let\mint@limits=\limits
	\fi
	\fi
	\ifx\mint@limits\displaylimits
	\ifx#5\displaystyle
	\let\mint@limits=\limits
	\fi
	\fi
	\ifx\mint@limits\limits
	\sbox0{$#7#3\m@th$}%
	\sbox2{$#7#4\m@th$}%
	\ifdim\wd0>\dimen2 %
	\dimen2=\wd0 %
	\fi
	\ifdim\wd2>\dimen2 %
	\dimen2=\wd2 %
	\fi
	\fi
	\rlap{%
		$#5%
		\vcenter{%
			\hbox to\dimen2{%
				\hss
				$#6{#2}\m@th$%
				\hss
			}%
		}%
		$%
	}%
	\endgroup
}
\usepackage{mathrsfs}
\usepackage{amssymb}
\usepackage{amsmath}
\usepackage{amsthm}
\usepackage{amsfonts}
\usepackage{color}

\definecolor{myhighlightcolor}{rgb}{1,1,0}
\usepackage{graphicx}
\usepackage[active]{srcltx}
\usepackage{tikz}
\usepackage{pgflibraryarrows}
\usepackage{pgflibrarysnakes}

\usepackage[cp1252]{inputenc}

\usepackage{mathrsfs}
\usepackage{graphicx}

\usepackage[active]{srcltx}

\allowdisplaybreaks

\usepackage{titletoc}
\titlecontents{section}[0pt]{\addvspace{2pt}\filright}
{\contentspush{\thecontentslabel\ }}
{}{\titlerule*[8pt]{.}\contentspage}

\def\nn{{\mathbb N}}

\def\dist{{\mathop\mathrm{\,dist\,}}}
\def\loc{{\mathop\mathrm{\,loc\,}}}

\def\lip{{\mathop\mathrm{\,Lip}}}

\def\bint{{\ifinner\rlap{\bf\kern.35em--}
		\int\else\rlap{\bf\kern.45em--}\int\fi}\ignorespaces}

\def\bbint{{\ifinner\rlap{\bf\kern.35em--}
		\hspace{0.078cm}\int\else\rlap{\bf\kern.45em--}\int\fi}\ignorespaces}

\def\diam{{\mathop\mathrm{\,diam\,}}}

\newcommand{\R}{\mathbb{R}}

\newtheorem{thm}{Theorem}[section]
\newtheorem{lem}[thm]{Lemma}%
\newtheorem{rem}[thm]{Remark}%
\newtheorem{cor}[thm]{Corollary}%
\newtheorem{defn}[thm]{Definition}%
\numberwithin{equation}{section}

\newtheoremstyle{customproof}%
{\topsep}%
{\topsep}%
{\itshape}%
{0pt}%
{\bfseries}%
{.}%
{0.5em}%
{}%

\theoremstyle{customproof}

\title
{\Large\bf
	On De Giorgi's Definition of Quasi-Riemannian Manifolds
}
\author{Hongyan Sun, Xiangyu Tang and Yuan Zhou}
\begin{document}
	
	\arraycolsep=1pt
	\allowdisplaybreaks
	\maketitle
	\begin{center}
		\begin{minipage}{13.5cm}\small
			\noindent{\bf Abstract.}\quad
			\setlength{\parindent}{2em}
			Let $A$ be a diffusion on $\mathbb R^n$ with $n\ge2$,
			and let $d_A$ be its intrinsic distance. We prove that the
			normalized $n$-dimensional Hausdorff measure $\mathcal H^n_{d_A}$
			has density $\sqrt{\det A^{-1}}$ with respect to Lebesgue measure
			if and only if, for every locally Lipschitz function $u$ on $\R^n$,
			the pointwise Lipschitz constant satisfies
			$\lip_{d_A}u=|\sqrt A\,Du|$ almost everywhere.
			
			Let $g$ be a measurable, locally uniformly elliptic
			Riemannian metric on an $n$-dimensional Lipschitz manifold $M$
			with $n\ge2$, and let $d_g$ be the corresponding Riemannian distance.
			As a consequence, we show that the Riemannian volume coincides
			with the normalized
			$n$-dimensional Hausdorff measure $\mathcal H^n_{d_g}$ if and only if,
			for every locally Lipschitz function $u$ on $M$,
			$\lip_{d_g}u=|\nabla_g u|_g$ almost everywhere.
			
		\end{minipage}
	\end{center}
	
	\section{Introduction}
	\label{sec:introduction}
	
	Let $M^n $ be an $n$-dimensional Lipschitz manifold, and $g$ be a measurable Riemannian metric satisfying locally uniformly elliptic condition.  Denote by $d_g$
	the Riemannian distance on $M$ determined by $g$.  	For definition of the Lipschitz manifold
	and measurable Riemannian metric, and also related
	and basic properties we refer to  \cite{Teleman1983,DeCeccoPalmieri1991,Norris1997} and collected in the Appendix.
	De Giorgi \cite{DeGiorgi1990} called $ (M,d_g,g)$ as a quasi-Riemannian manifold provided that
	\begin{enumerate}
		\item[(P1)] The Riemannian volume $\mu_g$ is given by the
		$n$-dimensional Hausdorff measure $\mathcal H^n_{d_g}$.
		
		\item[(P2)] %
		Each $f\in \lip(M,d_g)$  satisfies \(
		\operatorname{Lip}_{d_g}f=|\nabla_g f|_g\) almost everywhere.
		Here $\nabla_g $ denotes the  Riemannian gradient determined by $g$ and
		$\operatorname{Lip}_{d_g}f(x)$ denotes the pointwise Lipschitz constant.
	\end{enumerate}
	In  \cite[Chapter~3, Problems~1 and~2]{DeGiorgi1990},  he further asked the following two questions:
	\begin{enumerate}
		\item[(Q1)] Under what conditions on $g$ does (P1) hold?
		\item[(Q2)] Under what conditions on $g$ does (P2) hold?
	\end{enumerate}
	
	At first sight, the two questions concern rather different
	aspects of the geometry of $(M,d_g,g)$.
	Condition~\textup{(P1)} concerns the volume measure induced
	by $d_g$, while condition~\textup{(P2)} concerns the
	infinitesimal behavior of Lipschitz functions with respect
	to $d_g$.
	
	In local coordinates, the Riemannian volume density depends
	only on the determinant of the metric tensor.
	In dimensions $n\ge2$, this determinant alone carries
	insufficient information to recover the metric tensor.
	It is therefore natural to ask whether the coincidence of
	the Hausdorff measure and the Riemannian volume imposes
	any rigidity on the infinitesimal geometry of $(M,d_g)$.

	Our first main result establishes this rigidity and, in particular,
	the equivalence of \textup{(P1)} and \textup{(P2)}.
	We also give partial affirmative answers to Questions~\textup{(Q1)}
	and~\textup{(Q2)}.
	\begin{thm}\label{thm:1.1}
		The following are equivalent:
		\begin{enumerate}
			\item[(i)]
			For every $f\in\operatorname{Lip}(M,d_g)$,
			\(
			\operatorname{Lip}_{d_g}f=|\nabla_g f|_g\)
			$ \mu_g$-almost everywhere in  $M$.

			\item[(ii)]
			$\mathcal H^n_{d_g}=\mu_g$ as Borel measures on $M$.

			\item[(iii)]
			For almost all $p\in M$,
			for any Lipschitz curve $\gamma:(-\varepsilon,\varepsilon)\to(M,d_g)$
			with $\gamma(0)=p$ that is differentiable at $0$,
			we have
			\begin{equation}\label{eq:manifold-curve-speed}
				|\dot\gamma|_{d_g}(0)=|\dot\gamma(0)|_{g(p)}.
			\end{equation}
		\end{enumerate}
		
		Moreover, if $n=1$, or if $n\ge2$ and $M$ carries a compatible
		smooth structure with respect to which either $g$ is weakly lower
		semicontinuous or $g\in W^{1,p}_{\loc}(M)$ for some $p>n-1$,
		then \textup{(i)}, \textup{(ii)}, and \textup{(iii)} hold, and hence
		$(M,d_g,g)$ is a quasi-Riemannian manifold.
	\end{thm}

	The above equivalence is motivated by our study of diffusion on Euclidean spaces.
	A diffusion $A$ on $\R^n$ means that
	$A:\mathbb R^n\to\mathbb R^{n\times n}$ is a measurable symmetric matrix-valued function satisfying 		the ellipticity condition.  Denote by $d_A$ the corresponding intrinsic distance.  Motivated by Norris's work on the short-time behavior of the heat kernel, Sturm~\cite{Sturm1997} asked the following question.
	\begin{enumerate}
		\item [(Q1$^\prime$)]
		Is the diffusion $A$ determined by its intrinsic distance $d_A$?    That is,  whether $\lip_{d_A}u=|\sqrt ADu|$ almost everywhere for all   $u\in\lip(\R^n)$?
	\end{enumerate}
	Note that the diffusion $A$ induces a measurable  metric  $g_A$ on $\R^n$,
	that is,
	$$ g_{A,x}(\xi,\eta)=\langle A^{-1}(x)\xi,\eta\rangle \quad\forall \xi,\eta\in\R^n,$$
	and moreover, the intrinsic distance $d_A$ gives the measurable Riemannian distance of $g_A$. Thus  Question (Q1) for $(\R^n,g_A)$ is related to the question (Q1$^\prime$) closely.
	
	By Sturm~\cite{Sturm1997}, the answer to Question (Q1$^\prime$) is always positive
	when $A$ is continuous,  but not necessarily   positive when $A$ is not continuous.
	In  \cite{ksz},  a positive answer to  Question (Q1$^\prime$) is given
	when $A$ is weakly upper semicontinuous almost everywhere. Moreover, they considered
	the   diffusion
	$$A_{K,\delta}(x)=(1-\delta\chi_K(x))I_{n\times n} $$
	where $\delta\in(0,1)$ and $K$ is a compact subset of $\R^n$
	with positive measure and empty interior.
	Obviously,  $A_{K,\delta}$ fails to be upper semicontinuous in $K$.
	Examples were constructed therein to illustrate that
	both negative and  positive answers to Question (Q1$^\prime$) with the diffusion $A_{K,\delta}$ are possible,
	depending on the geometry of the set $K$.

	In particular, given any strictly increasing odd numbers
	$\Vec{a}=\{a_i\}_{i=1}^\infty$ with $\{\frac1{a_i}\}\in\ell^1$, and
	write $S_{\bf a}^n$ as the corresponding generalized Sierpinski carpet.
	Denote by $\{\psi_\epsilon\}_{\epsilon>0}$ as the smooth mollifier.
	For almost all $x\in S_{\bf a}^n$ and
	all $y\in\R^n$ close to $x$,
	they bound the $d_{A_{S_{\bf a}^n,\delta}\ast\psi_\epsilon}$--length of curve joining $x,y$ from below by
	$ \frac{1+o(1)}{\sqrt{1-\delta}}|x-y|$ uniformly all sufficiently small $\epsilon>0$.
	Using this they get
	\begin{equation}\label {dS} \liminf_{y\to x} \frac{d_{A_{S_{\bf a}^n,\delta}}(x,y)}{|x-y|}= \frac1{\sqrt{1-\delta}}\ \mbox{for almost all}\ x\in S_{\bf a}^n.
	\end{equation}
	From \eqref{dS} they deduced    $$\lip_{d_{A_{S_{\bf a}^n,\delta}}}u(x)=\bigl|\sqrt{A_{S_{\bf a}^n,\delta}(x)}\,Du(x)\bigr|\quad  \mbox{almost everywhere}$$
	for all $u\in\lip(\R^n)$. Moreover,
	denote by  $\mathcal H^n_{d}$
	the normalized $n$-Hausdorff measure corresponding to a distance $d$ on $\R^n$.
	Roughly viewing
	$d_{A_{S_{\bf a}^n,\delta}}(x,y)$ as $\frac1{\sqrt{1-\delta}}|x-y|$
	when $x\in S_{\bf a}^n$ and $y$ close to $x$, one would expect
	$$  \mathcal H^n_{d_{A_{S_{\bf a}^n,\delta}}} (E)= (1-\delta )^{-n/2} |E|\quad \quad\mbox{for all compact subsets}\ E\subset S_{\bf a}^n.$$

	The above results and expectation in generalized Sierpinski carpets enable us to find the following equivalence for any compact subset $K$;
	in particular,   find a geometric characterization of $K$
	to get the positive answer to Question (Q1$^\prime$), and also
	get  $\mathcal H^n_{d_{A_{K,\delta}}} =\sqrt{\det A_{K,\delta}^{-1}}\,\mathcal L^n$.
	
	\begin{thm}\label{thm:1.2}
		Let $K\subset\mathbb R^n$ be a compact subset with
		$ |K|>0$, and  $\delta\in(0,1)$.
		The following are equivalent:
		\begin{enumerate}
			\item[(i)] For all $u\in\lip(\R^n)$, %
			$ \lip_{d_{A_{K,\delta}}}u=\sqrt{1-\delta\chi_K }|Du|$ almost everywhere in $\R^n$.
			\item[(ii)] For any Borel set $E\subset K$, one has  $  \mathcal H^n_{d_{A_{K,\delta}}} (E)= (1-\delta )^{-n/2} |E|$. %
			Equivalently,
			$\mathcal H^n_{d_{A_{K,\delta}}}=(1-\delta\chi_K)^{-n/2}\,\mathcal L^n$.
			\item[(iii)]  For almost all $x\in K$,
			\begin{equation}\label{eq:two-phase-1}\lim_{y\to x}\frac{ d_{A_{K,\delta} }(x,y)}{|x-y|}=\frac1{\sqrt{1-\delta}}.	\end{equation}
			
			\item[(iv)]
			For almost all $x\in K$ and for all $\varepsilon>0$,
			there exists $r_\varepsilon(x)>0$ such that
			\begin{equation}\label{eq:path-geometry}
				\sqrt{1-\delta}\,\ell(\gamma)
				+\bigl(1-\sqrt{1-\delta}\bigr)\ell_K(\gamma)
				\ge|\gamma(1)-x|-\varepsilon\ell(\gamma)
			\end{equation}
			for any absolutely
			continuous curve $\gamma:[0,1]\to\mathbb R^n$ with
			$\gamma(0)=x$ and $\ell(\gamma)<r_\varepsilon(x)$,    where
			$\ell(\gamma)$ is Euclidean length
			and      $\ell_K(\gamma)$ is the length accumulated in $K$, that is,
			\[
			\ell(\gamma)
			:=\int_0^1|\dot\gamma(t)|\,dt,
			\qquad
			\ell_K(\gamma)
			:=\int_0^1
			\mathbf 1_K(\gamma(t))|\dot\gamma(t)|\,dt.
			\]
		\end{enumerate}
	\end{thm}
	
	The  condition (iv) does give  a geometric characterization of $K$.  When $K$ is
	above $S_{\bf a}^n$, one could also get condition (iv) from the lower bound of $d_{A_{S_{\bf a}^n,\delta}\ast\psi_\epsilon}$--length of curve  \cite{ksz}.
	The equivalence of (i) and (ii)   comes  surprisingly.

	We next extend the equivalence of (i), (ii), and (iii) in
	Theorem~\ref{thm:1.2} to arbitrary diffusions on $\mathbb R^n$
	and also their equivalence
	to a property of metric derivative of absolutely continuous curves.
	The metric derivative (or metric speed) of an absolutely continuous curve
	$\gamma:I\to(X,d)$ is given by
	$|\dot\gamma|_d(t):=\lim_{h\to0}\frac{d(\gamma(t+h),\gamma(t))}{|h|}$,
	which exists for almost every $t\in I$ by \cite[Theorem~2.2(i)]{Ambrosio1990}
	(see also \cite[Theorem~2]{Kirchheim1994} for the Lipschitz case).
	
	\begin{thm}\label{thm:1.3}
		Let $A$ be a diffusion on $\mathbb R^n$.
		The following are equivalent:
		\begin{enumerate}
			\item[(i)]
			For every $u\in\operatorname{Lip}(\mathbb R^n)$,
			$\operatorname{Lip}_{d_A}u=|\sqrt A Du|$
			almost everywhere in $\mathbb R^n$.
			
			\item[(ii)]
			$\mathcal H^n_{d_A}=\sqrt{\det A^{-1}}\,\mathcal L^n$.
			
			\item[(iii)]
			For almost all $x\in\mathbb R^n$,
			\begin{equation}\label{eq:tangency}
				\lim_{r\downarrow0}
				\sup_{\omega\in S^{n-1}}
				\left|
				\frac{d_A(x,x+r\omega)}{r}
				-\left|\sqrt{A^{-1}(x)}\,\omega\right|
				\right|=0.
			\end{equation}
			\item[(iv)]
			For almost all $x\in\mathbb R^n$ and all $\omega\in S^{n-1}$,
			\begin{equation}\label{eq:tangency-111}
				\lim_{r\downarrow0}
				\left|
				\frac{d_A(x,x+r\omega)}{r}
				-\left|\sqrt{A^{-1}(x)}\,\omega\right|
				\right|=0.
			\end{equation}
			
			\item[(v)]
			For almost every $x\in\mathbb R^n$, every
			$\varepsilon>0$, and every Lipschitz curve
			$\gamma:(-\varepsilon,\varepsilon)\to \mathbb R^n$
			with $\gamma(0)=x$ that is differentiable at $0$,
			\begin{equation}\label{eq:diffusion-curve-speed}
				|\dot\gamma|_{d_A}(0):=\lim_{s\to0}\frac{d_A(\gamma(s),\gamma(0))}{|s|}
				=\left|\sqrt{A^{-1}(x)}\,\dot\gamma(0)\right|.
			\end{equation}
		\end{enumerate}
	\end{thm}

	As  a consequence of above Theorem 1.3 and \cite{ksz} and \cite{Zhong2026},
	we have the following.
	It was shown in  \cite{ksz} that when $A$ is weakly upper semicontinuous almost everywhere,
	Question (Q1$^\prime$) has a
	positive answer.
	Zhong~\cite[Theorem~1.4\textup{(ii)}]{Zhong2026}
	recently gave an affirmative answer to Question~\textup{(Q2)}
	when $M$ is a smooth $n$-dimensional manifold, $n\ge2$,
	and $g$ is a measurable, locally uniformly elliptic Riemannian
	metric with $g\in W^{1,p}_{\mathrm{loc}}(M)$ for some $p>n-1$.
	By Theorem~\ref{thm:1.1}, Question~\textup{(Q1)} also has
	an affirmative answer under these assumptions.
	As a consequence we have the following.
	
	\begin{cor}
		Assume that  $A$ is a diffusion on $\R^n$.
		If $n=1$, or if $n\ge2$ and $A$ is weakly upper semicontinuous, or if  $n\ge2$
		and $A^{-1}\in W^{1,q}_\loc(\R^n)$  with $q>n-1$, then
		Theorem 1.3 (i)--(v) hold.
	\end{cor}
	\subsection{Ideas to prove Theorem~\ref{thm:1.2} and Theorem~\ref{thm:1.3}.}
	Observe that  the equivalence of  (i),(ii) and (iii) in Theorem~\ref{thm:1.2} is a consequence of Theorem~\ref{thm:1.3}.      However the approach is quite different.
	The proof of Theorem~\ref{thm:1.2} is done by-hand completely,
	where we only use definitions and the special structure of $A$;
	while the proof of  Theorem~\ref{thm:1.3} relies on Kirchheim's  differentiability of Lipschitz mapping and also area formula.
	
	{\it Ideas to get  Theorem~\ref{thm:1.2}.}
	The key bridge to prove  Theorem~\ref{thm:1.2} is  (iii) therein;
	indeed, we prove (iii)$\Leftrightarrow$(i), (iii)$\Leftrightarrow$(ii)  and (iii)$\Leftrightarrow$(iv) separately.   Observe that
	\begin{equation}\label{apriori}
		|x-y|\le d_{A_{K,\delta}}(x,y)
		\le \frac{|x-y|}{\sqrt{1-\delta}},
	\end{equation}
	
	{\it Proof of (iii)$\Leftrightarrow$(i) in Theorem~\ref{thm:1.2}.}
	Note that (i) follows directly from (iii).
	Under (i),  thanks to \eqref{apriori},
	to get (iii) we shall prove
	for any subsequence $y_k\to x$,
	\begin{equation}\label{eq:two-phase-tangency-lower-bound-intro}
		\liminf_{\substack{ k\to \infty }}
		\frac{d_{A_{K,\delta}}(x,y_k)}{|y_k-x|}
		\ge \frac{1}{\sqrt{1-\delta}}
	\end{equation}
	for almost all $x\in K$.
	Up to some subsequence,
	$\frac{y_k-x}{|y_k-x|}\to \omega_x\in S^{n-1}$.
	Applying (i) to the linear function 	$z\mapsto\xi\cdot z$ for all $\xi\in \mathbb Q^n$,
	we will get the desired lower bound \eqref{eq:two-phase-tangency-lower-bound-intro}.
	
	{\it Proof of (iii)$\Leftrightarrow$(iv) in Theorem~\ref{thm:1.2}.}
	The key is the path representation of $d_{A_{K,\delta}}$ established in
	Lemma~\ref{lem:two-phase-path-representation}.
	Thanks to it, one could prove (iii)$\Leftrightarrow$(iv)  in a standard way.

	{\it Proof of (iii)$\Leftrightarrow$(ii) in Theorem~\ref{thm:1.2}.}
	Under (iii),  note that $d_{A_{K,\delta}}(x,y)
	\le \frac{|x-y|}{\sqrt{1-\delta}} $
	implies
	\[
	\mathcal H^n_{d_{A_{K,\delta}}}(F)
	\le (1-\delta)^{-n/2}\mathcal L^n(F)
	\]
	for any Borel set $F\subset K$.
	For the reverse inequality, we need to prove \[
	\mathcal H^n_{d_{A_{K,\delta}}}(F)
	\ge (1-\epsilon)^n(1-\delta)^{-n/2}\mathcal L^n(F).
	\]
	for all sufficiently small $\epsilon>0$.  Up to a null set, we approximating $F $
	by
	\[
	F_m:=
	\left\{
	x\in F:
	d_{A_{K,\delta}}(x,y)
	\ge\frac{1-\varepsilon}{\sqrt{1-\delta}}\,|x-y|
	\text{ whenever }|y-x|<1/m
	\right\}.
	\]
	We only need to prove  for all $\eta<1/m$,
	\[
	\mathcal H^n_{d_{A_{K,\delta}},\eta}(F)
	\ge (1-\epsilon)^n(1-\delta)^{-n/2}\mathcal H^n_{|\cdot|,\eta}(F_m).
	\]
	For any countable cover
	$\{V_j\subset F_m\}_{j}$ of $F_m$ with $\diam_{d_{A_{K,\delta}}}V_j<\eta$,
	since  $$\diam V_j \le \frac{\sqrt{1-\delta}}{1-\epsilon}\diam_{d_{A_{K,\delta}}}V_j <\eta,$$ we  get
	$$\left(\frac{\sqrt{1-\delta}}{1-\varepsilon}\right)^n
	\frac{\alpha(n)}{2^n}\sum_j
	\bigl(\operatorname{diam}_{d_{A_{K,\delta}}}V_j\bigr)^n\ge  \mathcal H^n_{|\cdot|,\eta}(F_m) $$
	as desired.
	
	The difficult part is to prove (ii)$\Rightarrow$(iii).
	Fix $x\in K$ at which $K$ has Lebesgue density one and
	\eqref{eq:two-phase-upper-density} holds.
	Given any sequence $y_k\to x$ with $y_k\ne x$, we use (ii) to prove
	\eqref{eq:two-phase-tangency-lower-bound-intro} and hence (iii).
	Set
	\[
	r_k=|y_k-x|,\qquad
	\theta_k=1-\frac{\sqrt{1-\delta}\,d_{A_{K,\delta}}(x,y_k)}{r_k}
	\quad\text{and}\quad
	t_k=\frac{1-\theta_k/2}{\sqrt{1-\delta}}\,r_k.
	\]
	Observe that the key geometry relation
	\[
	B\bigl(x,  (1-\theta_k/2)r_k \bigr)
	\cup B\bigl(y_k, \theta_k  r_k/2  \bigr)
	\subset
	\overline B_{d_{A_{K,\delta}}}(x, t_k ).
	\]
	Since
	$$B\bigl(x, (1-\theta_k/2)r_k \bigr)\cap B\bigl(y_k, \theta_k r_k/2  \bigr)=\emptyset,$$
	we obtain
	\begin{align}\label{lowerboung-1}
		\mathcal L^n\bigl(
		\overline B_{d_{A_{K,\delta}}}(x,t_k )
		\bigr)
		& \ge \alpha(n) [(1-\theta_k/2)^n+(\theta_k/2)^n]r_k^n.
	\end{align}
	
	On the other hand, the key Lemma 3.2 gives
	$$\mathcal H^n_{d_{A_{K,\delta}}}(\overline B_{d_{A_{K,\delta}}}(x,t_k ))\le \alpha(n)t_k^n+o(t_k^n)
	$$
	for almost all $x\in K$.
	By (ii),
	$$ \mathcal H^n_{d_{A_{K,\delta}}}(\overline B_{d_{A_{K,\delta}}}(x,t_k ))=
	(1-\delta)^{-n/2}\mathcal L^n\bigl(
	\overline B_{d_{A_{K,\delta}}}(x,t_k)\cap  K
	\bigr)+ \mathcal L^n\bigl(
	\overline B_{d_{A_{K,\delta}}}(x,t_k)\setminus  K
	\bigr). $$
	At any density point $x$ of $K$,
	one has
	$$(1-\delta)^{-n/2}
	\mathcal L^n\bigl(
	\overline B_{d_{A_{K,\delta}}}(x,t_k)\setminus K
	\bigr)\le (1-\delta)^{-n/2}
	\mathcal L^n\bigl(\overline B(x,t_k)\setminus K\bigr)
	=o(t_k^n).$$
	Since
	$$1\le \frac{t_k}{r_k}= \frac{1-\theta_k/2}{\sqrt{1-\delta}} \le \frac1{\sqrt{1-\delta}},$$
	we have $o(t_k^n)=o(r_k^n)$.
	Thus
	\begin{align}\label{upperboung-1}
		\alpha(n)(1-\delta)^{n/2}t_k^n+o(r_k^n)
		\ge \mathcal L^n\bigl(
		\overline B_{d_{A_{K,\delta}}}(x,t_k)
		\bigr)+o(r_k^n).
	\end{align}
	
	Combining \eqref{upperboung-1} and \eqref{lowerboung-1}, we obtain
	$$ (1-\theta_k/2)^n+o(1)\ge (1-\theta_k/2)^n+(\theta_k/2)^n,$$
	that is, $\theta_k=o(1)$ as desired.
	
	Finally, the key Lemma 3.2 used above says the set
	\[
	\left\{
	x\in\mathbb R^n:
	\limsup_{t\downarrow0}
	\frac{
		\mathcal H^n_{d_{A_{K,\delta}}}
		\bigl(\overline B_{d_{A_{K,\delta}}}(x,t)\bigr)
	}{
		\alpha(n)t^n
	}
	>1
	\right\}\]
	is null set. Observe that it is the union of all
	$$
	F_{k,m}
	:=
	\left\{
	x\in B(0,m):
	\limsup_{t\downarrow0}
	\frac{
		\mathcal H^n_{d_{A_{K,\delta}}}
		\bigl(\overline B_{d_{A_{K,\delta}}}(x,t)\bigr)
	}{
		\alpha(n)t^n
	}
	>1+\frac1k
	\right\}.
	$$
	By a careful choosing of covering balls and Vitali's covering lemma we prove that
	for sufficiently small $\eta>0$,
	$$
	\mathcal H^n_{d_{A_{K,\delta}},\eta}(F_{k,m})
	\le (1+\frac1k)^{-1}
	[\mathcal H^n_{d_{A_{K,\delta}}}(F_{k,m})+\epsilon].
	$$
	Sending $\eta$ and then $\epsilon$ to $0$      we get the desired
	$
	\mathcal H^n_{d_{A_{K,\delta}}}(F_{k,m})=0.$

	{\it Ideas to get Theorem~\ref{thm:1.3}.}
	For the diffusion \(A\), consider the map
	\(
	F_A :
	\mathbb R^n
	\longrightarrow \ell ^\infty(\mathbb R^n)
	\) given by
	$F_A(y)=h_{A,y}$, where
	$$h_{A,y}(z)=d_A(y,z)-d_A(0,z)\quad\forall z\in\R^n.$$
	Obviously, $F_A$ is Lipschitz. By Theorem~\ref{kirch}, for almost
	every $x\in\R^n$, the limit $D_\xi[F_A](x)$ exists for every
	$\xi\in\R^n$. Write
	\[
	N_{A,x}(\xi)=D_\xi[F_A](x).
	\]
	Then
	$N_{A,x}$  is norm on $\R^n$
	and moreover,
	\begin{equation}
		\label{eq:general-metric-tangent-intro}
		\lim_{r\to0^+}\sup_{\xi \in S^{n-1}}
		\left|
		\frac{d_A(x,x+r\xi )}r-N_{A,x}(\xi)
		\right|=0.
	\end{equation}
	
	With the aid of this we could prove
	(iii)$\Leftrightarrow$(i) and (iii)$\Leftrightarrow$(ii).
	Note that the proofs of (iii)$\Leftrightarrow$(iv) and (iii)$\Leftrightarrow$(v) are both easy.
	
	{\it Proof of (iii)$\Leftrightarrow$(i) in Theorem~\ref{thm:1.3}.}
	Under (iii), we have
	\[
	N_{A,x}(v)=|\sqrt{A(x)^{-1}}\,v|,
	\qquad v\in\R^n,
	\]
	for almost every $x$. For $u\in\lip(\R^n)$, we apply
	Lemma~\ref{lem:metric-differential-general} to obtain
	$$	\lip_{d_A}u(x)=\limsup_{h\to0}\frac{|Du(x)\cdot h|}{d_A(x,x+h)}=N_{A,x}^*(Du(x))	=|\sqrt{A(x)}\,Du(x)|$$
	for almost every $x$.
	
	Under (i), we apply Lemma~\ref{lem:metric-differential-general}
	to $\ell_\xi(y)=\xi\cdot y$ and obtain
	\[
	N_{A,x}^*(\xi)
	=\lip_{d_A}\ell_\xi(x)
	=|\sqrt{A(x)}\,\xi|,
	\qquad \xi\in\mathbb Q^n,
	\]
	for almost every $x$. By continuity, we extend this equality to all
	$\xi\in\R^n$. By duality, we have
	$N_{A,x}(v)=|\sqrt{A(x)^{-1}}\,v|$ for all $v\in\R^n$,
	and we obtain (iii) from Lemma~\ref{lem:metric-differential-general-1}.
	
	{\it Proof of (iii)$\Leftrightarrow$(ii) in Theorem~\ref{thm:1.3}.}
	By Lemma~\ref{lem:general-volume-formula}, (ii) is equivalent to
	\[
	|\mathcal B_{N_{A,x}}|=\alpha(n)\sqrt{\det A(x)}
	\qquad\text{almost everywhere}.
	\]
	Lemma~\ref{lem:general-volume-density-rigidity} identifies this with
	$N_{A,x}(v)=|\sqrt{A(x)^{-1}}\,v|$ for all $v\in\R^n$ at almost every $x$,
	which is equivalent to (iii) by Lemma~\ref{lem:metric-differential-general-1}.
	
	\section{Preliminaries}
	\label{sec:geometric-preliminaries}
	
	Given any set $V\subset \R^n$ and any function $u$ in $V$,
	set
	$$\|u\|_{\lip(V)}=\sup_{x,y\in V,x\ne y} \frac{u(x)-u(y)}{|x-y|}.$$
	Denote by $\lip (V)$ all Lipschitz functions in $V$, that is, all functions $u$ in $V$
	with $\|u\|_{\lip(V)}<\infty $.
	Denote by $\lip_\loc(\R^n)$ the collection of all
	local Lipschitz functions $u$ in $\R^n$, that is,
	$\|u\|_{\lip(K)} <\infty $ for any compact set $K$.
	By Rademacher's theorem, $u\in \lip_\loc(\R^n)$ implies that
	$u$ is differentiable at almost all $x\in\R^n$, and
	$|Du(x)|= \lip u(x)$ at each such point $x$.
	Here and below, the pointwise Lipschitz constant
	\begin{equation}\label{pointlip}
		\lip u(x)=\limsup_{y\to x}\frac{|u(y)-u(x)|}{|x-y|}.
	\end{equation}
	Observe that for all open convex set $V$
	$$\|u\|_{\lip (V)}=\sup_{x\in V}\lip u(x).$$
	
	Denote by ${\rm BL}^+(\R^n,\R^n)$ the collection of positive definite symmetric
	bilinear forms $h$ on $\R^n$, that is, $h:\R^n\times\R^n\to\R$ satisfying
	$h(\xi,\xi)\ge0$, $h(\xi,\xi)=0$ if and only if $\xi=0$, and $h(\xi,\eta)=h(\eta,\xi)$.
	For each $h\in {\rm BL}^+(\R^n,\R^n)$, we write
	$$h(\xi,\eta)=\langle [h(e_i,e_j)]_{1\le i,j\le n}\xi,\eta\rangle,$$
	where $\xi=\sum_{i=1}^n\xi_ie_i=(\xi_1,\cdots,\xi_n)^T$, and
	the inner product $\langle\xi,\eta\rangle=\sum_{i=1}^n\xi_i\eta_i$.
	The matrix $[h(e_i,e_j)]_{1\le i,j\le n}$ is symmetric and positive definite.
	In this sense, ${\rm BL}^+(\R^n,\R^n)$ is identified with the collection of all
	positive definite symmetric $n\times n$ matrices, which is a subclass of $\R^{n\times n}$.
	When there is no confusion, we also use
	bilinear form $h$ to denote the corresponding matrix $[h(e_i,e_j)]_{1\le i,j\le n}$.
	
	We call $A$ a diffusion in $\mathbb R^n$ if
	$A:\mathbb R^n\to\mathbb R^{n\times n}$
	is a measurable symmetric matrix-valued function satisfying the ellipticity condition
	\[
	\frac{1}{L}|\xi|^2
	\leq \sum_{i,j=1}^n a_{ij}(x)\xi_i\xi_j
	\leq L|\xi|^2
	\qquad \forall \xi\in\mathbb R^n,\ \text{for almost every }x\in\R^n,
	\]
	where $L>1$ is a constant.
	The intrinsic distance $d_A$ determined by $A$ is defined by
	\begin{equation*}
		d_A(x,y):=
		\sup\left\{
		|u(x)-u(y)|:
		u\in\operatorname{Lip}_{\mathrm{loc}}(\mathbb R^n),
		\ |A^{1/2}Du|\le1\ \text{a.e.}
		\right\}\quad\forall x,y\in\R^n.
	\end{equation*}
	Uniform ellipticity gives the global distance comparison
	\begin{equation*}
		L^{-1/2}|x-y|
		\le d_A(x,y)
		\le L^{1/2}|x-y|,
		\qquad x,y\in\mathbb R^n.
	\end{equation*}
	The corresponding pointwise Lipschitz constant $\lip_{d_A}u(x)$
	is defined as \eqref{pointlip} with $|x-y|$ replaced by $d_A(x,y)$.
	One has
	\begin{equation*}
		\frac1L\lip u(x)
		\le \lip_{d_A}u(x)
		\le L \lip u(x)
		\qquad x\in\mathbb R^n.
	\end{equation*}
	
	The diffusion $A$ determines a uniformly elliptic bilinear form
	$g_A$ on $\mathbb R^n$ by
	\[
	g_A(x)(\xi,\eta)
	:=
	\langle A(x)^{-1}\xi,\eta\rangle,
	\qquad \xi,\eta\in\mathbb R^n,
	\]
	for almost every $x\in\mathbb R^n$.
	Equipped with the identity chart, $\mathbb R^n$ is a
	Lipschitz manifold, and $g_A$ is a measurable, uniformly
	elliptic Riemannian metric on $\R^n$.
	For every $u\in\operatorname{Lip}_{\mathrm{loc}}(\mathbb R^n)$,
	the coordinate gradient formula gives
	\begin{equation*}
		\nabla_{g_A}u(x)=A(x)Du(x),
		\qquad
		|\nabla_{g_A}u|_{g_A}(x)=|\sqrt{A(x)}Du(x)|
	\end{equation*}
	for almost all $x\in\mathbb R^n$.
	The corresponding Riemannian volume is
	\begin{equation*}
		\mu_A:=\mu_{g_A}
		=\sqrt{\det A^{-1}}\mathcal L^n.
	\end{equation*}
	In particular, $\mu_A$ and $\mathcal L^n$ have the same
	null sets.
	
	For the basic definitions and properties of Lipschitz manifolds,
	locally uniformly elliptic Riemannian metrics, Riemannian distance,
	and Riemannian volume, we refer to the appendix.
	In the appendix we also collect some results used in the proof of
	Theorem~\ref{thm:1.1}. In its final subsection, we define weak upper
	and lower semicontinuity of the metric when the manifold carries
	a compatible smooth structure.
	
	Finally, we recall the construction of the generalized
	Sierpinski carpet $S_{\bf a}^n$.
	\begin{defn}\label{def:generalized-sierpinski-carpet}
		\normalfont
		Let $n\ge2$ and ${\bf a}=\{a_j\}_{j\in\mathbb N}$,
		where $a_j\in\{3,5,7,\ldots\}$.
		Following \cite[Section~3.2]{ksz}, we construct
		$S_{\bf a}^n\subset[0,1]^n$ as follows.
		
		Set $S_{{\bf a},0}^n:=[0,1]^n$.
		At step $m\ge1$, subdivide each retained cube from
		step $m-1$ into $a_m^n$ congruent closed subcubes
		with pairwise disjoint interiors, and remove the
		interior of the central subcube.
		Let $S_{{\bf a},m}^n$ be the union of the retained subcubes.
		The generalized Sierpinski carpet associated to
		${\bf a}$ is
		\[
		S_{\bf a}^n:=\bigcap_{m=0}^{\infty}S_{{\bf a},m}^n.
		\]
	\end{defn}
	
	The set $S_{\bf a}^n$ is compact and has empty interior.
	Moreover,
	\[
	|S_{{\bf a},m}^n|
	=\prod_{j=1}^{m}(1-a_j^{-n}),
	\qquad
	|S_{\bf a}^n|
	=\prod_{j=1}^{\infty}(1-a_j^{-n}).
	\]
	Consequently,
	\[
	|S_{\bf a}^n|>0
	\quad\Longleftrightarrow\quad
	\sum_{j=1}^{\infty}a_j^{-n}<\infty.
	\]

	\section{Proof of Theorem~\ref{thm:1.2}}
	
	Throughout this section, let $A_{K,\delta}$ be as defined in the introduction, where
	$K$ is a fixed compact subset of $\R^n$
	with $|K|>0$, and $\delta\in(0,1)$ is a fixed number.
	First, we  establish the following path representation of $d_{A_{K,\delta}}$.
	\begin{lem}
		\label{lem:two-phase-path-representation}
		For every $x,y\in\mathbb R^n$,
		\begin{equation}\label{eq:two-phase-path-representation}
			d_{A_{K,\delta}}(x,y)
			=
			\inf_{\substack{
					\gamma\in AC([0,1];\mathbb R^n)\\
					\gamma(0)=x,\ \gamma(1)=y
			}}
			\left[
			\ell(\gamma)
			+
			\bigl((1-\delta)^{-1/2}-1\bigr)\ell_K(\gamma)
			\right].
		\end{equation}
		In particular,
		\begin{equation}\label{eq:two-phase-distance-bounds}
			|x-y|
			\le d_{A_{K,\delta}}(x,y)
			\le \frac{|x-y|}{\sqrt{1-\delta}}.
		\end{equation}
		and
		\begin{equation}\label{idenKc}
			d_{A_{K,\delta}}(x,y)=	|x-y| \quad\forall x\in K^\complement, |x-y|<\dist(x,K ).
		\end{equation}
	\end{lem}
	
	\begin{proof} We only need to prove (3.1), since (3.2) follows (3.1)  with  $  \gamma$  as the line-segment joining $x,y$.
		We first prove the inequality ``$\le$'' in
		\eqref{eq:two-phase-path-representation}.
		For this, it suffices to show that
		\[
		|u(y)-u(x)|
		\le
		\ell(\gamma)
		+\bigl[(1-\delta)^{-1/2}-1\bigr]\ell_K(\gamma)
		\]
		for every $u\in\operatorname{Lip}_{\mathrm{loc}}(\mathbb R^n)$
		satisfying $|\sqrt {A_{K,\delta}}Du|\le1$ almost everywhere
		in $\mathbb R^n$ and every absolutely continuous curve
		$\gamma$ from $x$ to $y$.
		
		For such $u$, the definition of $A_{K,\delta}$ gives
		\[
		|Du|\le(1-\delta)^{-1/2}
		\quad\text{a.e. in }\mathbb R^n,
		\qquad
		|Du|\le1
		\quad\text{a.e. in }K^\complement.
		\]
		These bounds, together with the continuity of $u$,
		imply that $u$ is globally Lipschitz with constant
		$(1-\delta)^{-1/2}$ and Lipschitz with constant $1$
		on every Euclidean ball contained in $K^\complement$.
		
		Now fix an absolutely continuous curve $\gamma$
		from $x$ to $y$. Then $u\circ\gamma$ is absolutely continuous in $[0,1]$.
		For almost every $t\in(0,1)$, both $\gamma$ and
		$u\circ\gamma$ are differentiable.
		At such $t$, if $\gamma(t)\in K^\complement$, then for sufficiently small $h>0$,
		the continuity of $\gamma$   ensures that $\gamma(t+h)$
		and $\gamma(t)$ lie in a common Euclidean ball contained
		in $K^\complement$, on which $u$ is Lipschitz with constant $1$.
		If $\gamma(t)\in K$, we use the global Lipschitz constant
		$(1-\delta)^{-1/2}$ of $u$. Thus
		\[
		\begin{aligned}
			|(u\circ\gamma)'(t)|
			&=\lim_{h\to0}
			\frac{|u(\gamma(t+h))-u(\gamma(t))|}{|h|}\\
			&\le
			\frac{1}{\sqrt{1-\delta\mathbf 1_K(\gamma(t))}}
			\lim_{h\to0}
			\frac{|\gamma(t+h)-\gamma(t)|}{|h|}\\
			&=
			\frac{|\dot\gamma(t)|}
			{\sqrt{1-\delta\mathbf 1_K(\gamma(t))}}.
		\end{aligned}
		\]
		Integrating along $\gamma$ therefore gives
		\[
		\begin{aligned}
			|u(y)-u(x)|
			&=
			\left|\int_0^1(u\circ\gamma)'(t)\,dt\right|\\
			&\le
			\int_0^1
			\frac{|\dot\gamma(t)|}
			{\sqrt{1-\delta\mathbf 1_K(\gamma(t))}}\,dt\\
			&=
			\int_0^1|\dot\gamma(t)|\,dt
			+\bigl((1-\delta)^{-1/2}-1\bigr)
			\int_0^1\mathbf 1_K(\gamma(t))|\dot\gamma(t)|\,dt\\
			&=
			\ell(\gamma)
			+\bigl((1-\delta)^{-1/2}-1\bigr)\ell_K(\gamma)
		\end{aligned}
		\]
		as desired.
		
		We next prove the   inequality "$\ge$`` in
		\eqref{eq:two-phase-path-representation}.
		Fix $x\in\mathbb R^n$ and let $v_x(z)$
		$$v_x(z)=
		\inf_{\substack{
				\gamma\in AC([0,1];\mathbb R^n)\\
				\gamma(0)=x,\ \gamma(1)=z
		}}
		\left[
		\ell(\gamma)
		+
		\bigl((1-\delta)^{-1/2}-1\bigr)\ell_K(\gamma)
		\right].$$
		First,   note that the straight segment from $x$ to $z$ gives
		$$|x-z|\le v_x(z)\le \frac1{\sqrt{1-\delta}} |z-x|.$$
		It then suffices to prove that
		\begin{equation}\label{v-diff}
			v_x\in\operatorname{Lip}_{\mathrm{loc}}(\mathbb R^n),
			\qquad
			|\sqrt{A_{K,\delta}}Dv_x|\le1
			\quad\text{a.e. in }\mathbb R^n.
		\end{equation}
		Indeed,  these properties will give
		\[
		d_{A_{K,\delta}}(x,y)
		\ge  v_x(y)-v_x(x)
		=v_x(y)
		\]
		as desired.

		Thanks to Rademacher theorem, to get \eqref{v-diff} we only need to show that $v_x$ is globally Lipschitz with
		constant $(1-\delta)^{-1/2}$, and  has  Lipschitz constant $1$
		on every Euclidean ball $B\subset K^\complement$.
		
		To this end, given any $z,w\in\mathbb R^n$ and let $\gamma$ be any absolutely
		continuous curve from $x$ to $w$.
		Combining $\gamma$ with the straight segment $I_{w,z}$  from $w$ to $z$, and
		reparameterizing,  we get a new absolutely curve $\widetilde \gamma$  on  $[0,1]$ from $x$ to $z$.
		We then have
		\begin{align*}
			v_x(z)
			&\le \ell(\widetilde \gamma)
			+\bigl((1-\delta)^{-1/2}-1\bigr)\ell_K(\widetilde\gamma)
			\\
			&=
			\ell(\gamma)
			+\bigl((1-\delta)^{-1/2}-1\bigr)\ell_K(\gamma)
			+ \ell(I_{w,z})
			+\bigl((1-\delta)^{-1/2}-1\bigr)\ell_K(I_{w,z})
		\end{align*}
		Taking the infimum over $\gamma$ gives
		$$v_x(z)\le v_x(w)+\ell(I_{w,z})
		+\bigl((1-\delta)^{-1/2}-1\bigr)\ell_K(I_{w,z}).$$
		Exchanging $z$ and $w$, we obtain
		$$|v_x(z)-v_x(w)|
		\le\ell(I_{w,z})
		+\bigl((1-\delta)^{-1/2}-1\bigr)\ell_K(I_{w,z}).$$
		Since $$\ell(I_{w,z})
		+\bigl((1-\delta)^{-1/2}-1\bigr)\ell_K(I_{w,z})\le \frac{|z-w|}{\sqrt{1-\delta}}, $$
		we get $$|v_x(z)-v_x(w)|\le  \frac{|z-w|}{\sqrt{1-\delta}},$$
		that is $v_x\in \lip(\R^n)$.
		
		Moreover,
		given any Euclidean ball $B\subset K^\complement$,
		for any $z,w\in B$, the line-segment $I_{w,z}\subset  B$. Since
		$$|v_x(z)-v_x(w)|\le \ell(I_{w,z})
		+\bigl((1-\delta)^{-1/2}-1\bigr)\ell_K(I_{w,z})\le  |z-w|,$$
		as desired.
	\end{proof}
	\begin{lem}\label{lem:two-phase-upper-density}
		For Lebesgue almost every $x\in\mathbb R^n$,
		\begin{equation}\label{eq:two-phase-upper-density}
			\limsup_{t\downarrow0}
			\frac{
				\mathcal H^n_{d_{A_{K,\delta}}}
				\bigl(\overline B_{d_{A_{K,\delta}}}(x,t)\bigr)
			}{
				\alpha(n)t^n
			}
			\le1.
		\end{equation}
	\end{lem}
	
	\begin{proof}
		By \eqref{eq:two-phase-distance-bounds},
		\begin{equation}\label{eq:two-phase-measure-comparison}
			\mathcal L^n(F)
			\le \mathcal H^n_{d_{A_{K,\delta}}}(F)
			\le (1-\delta)^{-n/2}\mathcal L^n(F)
		\end{equation}
		for every Borel set $F\subset\mathbb R^n$.
		It follows that
		$\mathcal H^n_{d_{A_{K,\delta}}}$ is a
		Borel regular measure on $\mathbb R^n$ with the same null sets
		as $\mathcal L^n$.
		Moreover, since
		$$ B(x,\sqrt{1-\delta }r)\subset     B_{ d_{A_{K,\delta}}}(x,r)\subset B(x,r)$$
		we have        $$\mathcal H^n_{d_{A_{K,\delta}}}(B_{ d_{A_{K,\delta}}}(x,r))\asymp
		\mathcal L^n(B_{ d_{A_{K,\delta}}}(x,r))\asymp r^n$$
		
		Observe that
		\[
		\left\{
		x\in\mathbb R^n:
		\limsup_{t\downarrow0}
		\frac{
			\mathcal H^n_{d_{A_{K,\delta}}}
			\bigl(\overline B_{d_{A_{K,\delta}}}(x,t)\bigr)
		}{
			\alpha(n)t^n
		}
		>1
		\right\}
		=
		\bigcup_{k,m\in\mathbb N}F_{k,m},
		\]
		where
		\begin{equation}\label{eq:two-phase-density-failure}
			F_{k,m}
			:=
			\left\{
			x\in B(0,m):
			\limsup_{t\downarrow0}
			\frac{
				\mathcal H^n_{d_{A_{K,\delta}}}
				\bigl(\overline B_{d_{A_{K,\delta}}}(x,t)\bigr)
			}{
				\alpha(n)t^n
			}
			>1+\frac1k
			\right\}.
		\end{equation}
		Observe that each $F_{k,m}$ is a  Borel set  with  has finite
		$\mathcal L^n$-measure.
		Thanks to this, to get \eqref{eq:two-phase-upper-density} we only need to prove that
		\[
		\mathcal H^n_{d_{A_{K,\delta}}}(F_{k,m})=0
		\qquad\text{for every }k,m\ge1.
		\]
		
		Below, fix integers $k,m\ge1$.
		Given $\varepsilon>0$, outer regularity provides
		an open set $U\supset F_{k,m}$ such that
		\[
		\mathcal H^n_{d_{A_{K,\delta}}}(U)
		\le
		\mathcal H^n_{d_{A_{K,\delta}}}(F_{k,m})
		+\varepsilon.
		\]
		Fix $\eta>0$ and consider the family $\mathcal B$
		of all closed balls
		$\overline B_{d_{A_{K,\delta}}}(x,t)$ with
		$x\in F_{k,m}$ and $0<t<\eta/2$ such that
		\[
		\begin{gathered}
			\overline B_{d_{A_{K,\delta}}}(x,t)\subset U, \text{and}\
			\mathcal H^n_{d_{A_{K,\delta}}}
			\bigl(\overline B_{d_{A_{K,\delta}}}(x,t)\bigr)
			>
			\left(1+\frac1k\right)\alpha(n)t^n.
		\end{gathered}
		\]
		By the Vitali covering theorem
		\cite[Theorem~2.1.7]{Inversi2020},
		there are an at most countable family of pairwise
		disjoint balls
		$
		\overline B_{d_{A_{K,\delta}}}(x_j,t_j)\in\mathcal B
		$
		such that
		\[
		\mathcal H^n_{d_{A_{K,\delta}}}
		\left(
		F_{k,m}\setminus\bigcup_j
		\overline B_{d_{A_{K,\delta}}}(x_j,t_j)
		\right)=0.
		\]
		Therefore,
		$$
		\mathcal H^n_{d_{A_{K,\delta}},\eta}(F_{k,m})
		\le \mathcal H^n_{d_{A_{K,\delta}},\eta}
		\left(\bigcup_j\overline B_{d_{A_{K,\delta}}}(x_j,t_j)\right)
		\le
		\sum_j
		\mathcal H^n_{d_{A_{K,\delta}},\eta}
		\bigl(\overline B_{d_{A_{K,\delta}}}(x_j,t_j)\bigr)
		\le
		\sum_j\alpha(n)t_j^n.
		$$
		
		By the defining inequality for $\mathcal B$ and the
		pairwise disjointness of the selected balls in $U$,
		\[
		\begin{aligned}
			\sum_j\alpha(n)t_j^n
			&\le
			\left(1+\frac1k\right)^{-1}
			\sum_j
			\mathcal H^n_{d_{A_{K,\delta}}}
			\bigl(\overline B_{d_{A_{K,\delta}}}(x_j,t_j)\bigr)\\
			&\le
			\left(1+\frac1k\right)^{-1}
			\mathcal H^n_{d_{A_{K,\delta}}}(U)\\
			&\le
			\left(1+\frac1k\right)^{-1}
			\left(
			\mathcal H^n_{d_{A_{K,\delta}}}(F_{k,m})
			+\varepsilon
			\right).
		\end{aligned}
		\]
		Therefore,
		\[
		\mathcal H^n_{d_{A_{K,\delta}},\eta}(F_{k,m})
		\le
		\left(1+\frac1k\right)^{-1}
		\left(
		\mathcal H^n_{d_{A_{K,\delta}}}(F_{k,m})
		+\varepsilon
		\right).
		\]
		Letting $\eta\to0$ one gets
		\[
		\mathcal H^n_{d_{A_{K,\delta} }}(F_{k,m})
		\le
		\left(1+\frac1k\right)^{-1}
		\left(
		\mathcal H^n_{d_{A_{K,\delta}}}(F_{k,m})
		+\varepsilon
		\right),
		\]
		and hence,
		\(
		\mathcal H^n_{d_{A_{K,\delta}}}(F_{k,m})
		\le k\varepsilon.
		\)
		As $\varepsilon>0$ is arbitrary, we conclude that
		\(
		\mathcal H^n_{d_{A_{K,\delta}}}(F_{k,m})=0
		\)
		as desired.
	\end{proof}
	
	Below we prove
	(iii)$\Leftrightarrow$(i), (iii)$\Leftrightarrow$(ii), and (iii)$\Leftrightarrow$(iv) in Theorem~\ref{thm:1.2} separately.
	By \eqref{eq:two-phase-path-representation} and
	\eqref{eq:two-phase-distance-bounds}, $d_{A_{K,\delta}}$
	agrees with the Euclidean distance on every Euclidean
	ball contained in $K^\complement$.
	In particular, $\lim_{y\to x} d_{A_{K,\delta}}(x,y)/|x-y|=1$
	for every $x\in K^\complement$.
	Covering $K^\complement$ by countably many such balls also gives
	\begin{equation}\label{eq:two-phase-complement-volume}
		\mathcal H^n_{d_{A_{K,\delta}}}|_{K^\complement}
		=
		\mathcal L^n|_{K^\complement}.
	\end{equation}
	
	\begin{proof}[Proof of  \textup{(i)} $\Leftrightarrow$ \textup{(iii)} in Theorem~\ref{thm:1.2}]
		
		First assume that (iii) holds.
		Given any $u\in\operatorname{Lip}(\mathbb R^n)$, by Rademacher's
		theorem, \textup{(iii)}, and \eqref{idenKc}, for almost every
		$x\in\mathbb R^n$, $u$ is differentiable at $x$ and
		\[
		\lim_{y\to x}\frac{d_{A_{K,\delta}}(x,y)}{|x-y|}
		=(1-\delta\chi_K(x))^{-1/2}.
		\]
		At each such $x$,
		\[
		\begin{aligned}
			\operatorname{Lip}_{d_{A_{K,\delta}}}u(x)
			&=
			\limsup_{\substack{h\to0\\h\ne0}}
			\frac{|Du(x)\cdot h+o(|h|)|}
			{[1-\delta\chi_K(x)]^{-1/2}|h|+o(|h|)} =\sqrt{1-\delta\chi_K(x)}\,|Du(x)|,
		\end{aligned}
		\]
		that is,  \textup{(i)} holds.

		Next assume that (i) holds.
		For each $\xi\in\mathbb Q^n\setminus\{0\}$, apply \textup{(i)} to the linear functions
		$z\mapsto\xi\cdot z$, we know that
		\begin{equation}\label{eq:two-phase-linear-slopes}
			\limsup_{\substack{h\to0\\h\ne0}}
			\frac{|\xi\cdot h|}{d_{A_{K,\delta}}(x,x+h)}
			=
			\sqrt{1-\delta}\,|\xi|
		\end{equation}
		for almost all $x\in K$.
		Since $\mathbb Q^n\setminus\{0\}$ is countable, there exists a subset
		$K^\prime\subset K$ with
		$|K\setminus K^\prime|=0$ so that
		\eqref{eq:two-phase-linear-slopes}
		holds for all $\xi\in\mathbb Q^n\setminus\{0\}$ and  $x\in  K^\prime$.

		To get (iii), by \eqref{eq:two-phase-distance-bounds}, it remains to prove that
		for any $x\in K^\prime$,
		\begin{equation}\label{eq:two-phase-tangency-lower-bound}
			\liminf_{\substack{y\to x\\y\ne x}}
			\frac{d_{A_{K,\delta}}(x,y)}{|y-x|}
			\ge \frac{1}{\sqrt{1-\delta}}.
		\end{equation}
		Choose $y_k\to x$ with $y_k\ne x$  such that
		\begin{equation}\label{eq:two-phase-liminf-sequence}
			\lim_{k\to\infty}
			\frac{d_{A_{K,\delta}}(x,y_k)}{|y_k-x|}
			=
			\liminf_{\substack{y\to x\\y\ne x}}
			\frac{d_{A_{K,\delta}}(x,y)}{|y-x|}.
		\end{equation}
		Up to some subsequence, we may assume that
		$
		\frac{y_k-x}{|y_k-x|}
		\longrightarrow\omega_x
		$ for some $\omega_x\in S^{n-1}$.
		
		For each $\xi\in\mathbb Q^n\setminus\{0\}$,
		\eqref{eq:two-phase-linear-slopes} gives
		\begin{equation}\label{eq:two-phase-sequence-slopes}
			\limsup_{k\to\infty}
			\frac{|\xi\cdot(y_k-x)|}{d_{A_{K,\delta}}(x,y_k)}
			\le
			\sqrt{1-\delta}\,|\xi|.
		\end{equation}
		Combining \eqref{eq:two-phase-sequence-slopes} with
		\eqref{eq:two-phase-liminf-sequence}, we obtain
		\begin{align*}
			|\xi\cdot\omega_x|&= \lim_{k\to\infty}
			\frac{|\xi\cdot(y_k-x)|}{ |x-y_k |}\\
			&= \lim_{k\to\infty}
			\frac{|\xi\cdot(y_k-x)|}{d_{A_{K,\delta}}(x,y_k)}\frac{d_{A_{K,\delta}}(x,y_k)}{ |x-y_k |}\\
			&= \limsup _{k\to\infty}
			\frac{|\xi\cdot(y_k-x)|}{d_{A_{K,\delta}}(x,y_k)}\liminf _{k\to\infty}\frac{d_{A_{K,\delta}}(x,y_k)}{ |x-y_k |}\\
			&\le
			\sqrt{1-\delta}\,|\xi|\,
			\liminf_{\substack{y\to x\\y\ne x}}
			\frac{d_{A_{K,\delta}}(x,y)}{|y-x|}.
		\end{align*}
		By the density of $\mathbb Q^n$ in $\mathbb R^n$,
		\[
		\sup_{\xi\in\mathbb Q^n\setminus\{0\}}
		\frac{|\xi\cdot\omega_x|}{|\xi|}
		=1.
		\]
		Consequently, we get \eqref{eq:two-phase-tangency-lower-bound}.
	\end{proof}
	
	\begin{proof}[Proof of \textup{(ii)} $\Leftrightarrow$ \textup{(iii)} in Theorem~\ref{thm:1.2}]
		
		First, assume that (iii) holds. Obviously,
		to get (ii), by \eqref{eq:two-phase-complement-volume}, it remains
		to prove
		\[
		\mathcal H^n_{d_{A_{K,\delta}}}(F)
		=(1-\delta)^{-n/2}\mathcal L^n(F)
		\]
		for every Borel set $F\subset K$.
		By \eqref{eq:two-phase-measure-comparison}, it suffices to prove,
		for any $\epsilon\in(0,1/2)$,
		\begin{align}\label{HF}
			\mathcal H^n_{d_{A_{K,\delta}}}(F)
			\ge (1-\epsilon)^n(1-\delta)^{-n/2}\mathcal L^n(F).
		\end{align}
		
		Fix $\epsilon\in(0,1/2)$ and define
		\[
		K_m:=
		\left\{
		x\in K:
		d_{A_{K,\delta}}(x,y)
		\ge\frac{1-\epsilon}{\sqrt{1-\delta}}\,|x-y|
		\text{ whenever }|y-x|<1/m
		\right\}.
		\]
		Then $K_m$ is closed
		and  $K_m\subset K_{m+1}$.
		The set $K^\prime=\cup_{m\in\mathbb N}K_m$
		contains every $x\in K$ such that
		$$
		\liminf_{\substack{y\to x\\y\ne x}}
		\frac{d_{A_{K,\delta}}(x,y)}{|x-y|}
		>
		\frac{1-\epsilon}{\sqrt{1-\delta}}.
		$$
		By \textup{(iii)}, we know that
		$\mathcal L^n(K\setminus K^\prime)=0$ and hence
		$\mathcal H^n_{d_{A_{K,\delta}}}(F\setminus K^\prime)=0$.
		Write    $F_m^\prime= F\cap K_m$ and $F^\prime= F\cap K^\prime$.
		Then $F_m^\prime\subset F_{m+1}^\prime$ and $F^\prime =\cup_m  F_m^\prime$.
		It then suffices to show that, for all $m\in\mathbb N$ and   $0<\eta<1/m$
		\begin{equation}\label{Heta}
			\mathcal H^n_{d_{A_{K,\delta}},\eta}(F ^\prime_m)\ge (1-\epsilon)^n (1-\delta)^{-n/2} \mathcal H^n_{|\cdot|,\eta}(F_m^\prime).
		\end{equation}
		Indeed, if this holds, letting $\eta\to0$, we get
		$$\mathcal H^n_{d_{A_{K,\delta}} }(F ^\prime_m)\ge(1-\epsilon)^n (1-\delta)^{-n/2}\mathcal L^n(F_m^\prime).$$
		Sending $m\to \infty$, we get
		$$\mathcal H^n_{d_{A_{K,\delta}} }(F ^\prime )\ge(1-\epsilon)^n (1-\delta)^{-n/2}\mathcal L^n(F^\prime).$$
		and hence, the desired  \eqref{HF}.
		
		Below we prove \eqref{Heta}. %
		By definition, we only need to show that for any countable cover
		$\{V_j\}_{j}$ of $F^\prime_m$ with $\diam_{d_{A_{K,\delta}}}V_j<\eta$, it holds that
		\begin{align}\label{HetaV}
			\left(\frac{\sqrt{1-\delta}}{1-\varepsilon}\right)^n
			\frac{\alpha(n)}{2^n}\sum_j
			\bigl(\operatorname{diam}_{d_{A_{K,\delta}}}V_j\bigr)^n\ge  \mathcal H^n_{|\cdot|,\eta}(F_m^\prime).
		\end{align}
		Note that, up to considering $V_j\cap F^\prime_m$,  we may assume that
		$V_j\subset F_m^\prime$ for all $j$.
		Since 	 \eqref{eq:two-phase-distance-bounds} implies
		\[
		\operatorname{diam}_{|\cdot|} V_j
		\le \operatorname{diam}_{d_{A_{K,\delta}}}V_j
		<\eta<1/m,
		\]
		we have
		\begin{align}\label{HEeta} \mathcal H^n_{|\cdot|,\eta}(F^\prime _m)
			\le \frac{\alpha(n)}{2^n}\sum_j
			\bigl(\operatorname{diam}_{|\cdot|} V _j\bigr)^n.
		\end{align}
		For any $x,y\in V_j$, since $x\in K_m$ and $|x-y|<1/m$,  by definition of $K_m$, one has
		$$
		|x-y|
		\le \frac{\sqrt{1-\delta}}{1-\varepsilon}\,
		d_{A_{K,\delta}}(x,y).
		$$
		and hence
		$$
		\operatorname{diam}_{|\cdot|} V_j
		\le \frac{\sqrt{1-\delta}}{1-\varepsilon}\,
		\operatorname{diam}_{d_{A_{K,\delta}}}V_j.
		$$
		This together with \eqref{HEeta} gives \eqref{HetaV} as desired.  Thus (ii) holds.
		
		On the other hand, we assume (ii) holds.
		Assume that $x$ is a
		Lebesgue density point of $ K$ satisfying
		\eqref{eq:two-phase-upper-density}.
		To get \eqref{eq:two-phase-1}, we only need to show that,
		for any sequence  $\{y_k\}_k$  with  $y_k\to x$ and $y_k\ne x$, one has
		\begin{equation}\label{dykx}
			\frac{d_{A_{K,\delta}}(x,y_k)}{|x-y_k|}\to \frac1{\sqrt{1-\delta}}.
		\end{equation}
		Given any such sequence $\{y_k\}_k$, set
		\[
		\begin{gathered}
			r_k =|y_k-x|\ \text{and}\
			\theta_k =
			1-\frac{\sqrt{1-\delta}\,
				d_{A_{K,\delta}}(x,y_k)}{r_k}
		\end{gathered}
		\]
		Since \eqref{eq:two-phase-distance-bounds} implies
		$$r_k=|x-y_k| \le d_{A_{K,\delta}}(x,y_k)\le\frac1{\sqrt{1-\delta}}|x-y_k|=\frac{r_k}{\sqrt{1-\delta}}, $$
		we have
		$$0\le\theta_k\le1-\sqrt{1-\delta}. $$
		Note that \eqref{dykx} is reduced to  $\lim_{k\to\infty}\theta_k=0$.

		Note that
		$$d_{A_{K,\delta}}(x,y_k)=  \frac{1-\theta_k } {\sqrt{1-\delta}}r_k.$$
		Choose
		$$t_k= \frac{1-\theta_k/2 } {\sqrt{1-\delta}}r_k.$$
		We further observe that
		\[
		B\bigl(x,  (1-\theta_k/2)r_k \bigr)
		\cup B\bigl(y_k, \theta_k  r_k/2  \bigr)
		\subset
		\overline B_{d_{A_{K,\delta}}}(x, t_k ).
		\]
		Indeed,  for
		$z\in B\bigl(x, (1-\theta_k/2)r_k \bigr)$,
		by \eqref{eq:two-phase-distance-bounds},
		\[
		d_{A_{K,\delta}}(x,z)
		\le \frac{|z-x|}{\sqrt{1-\delta}}\le \frac{1-\theta_k/2}{\sqrt{1-\delta}}r_k= t_k
		\]
		For $z\in B\bigl(y_k, \theta_k r_k/2  \bigr)$, by the triangle inequality,
		and \eqref{eq:two-phase-distance-bounds} give
		\[
		\begin{aligned}
			d_{A_{K,\delta}}(x,z)
			&\le d_{A_{K,\delta}}(x,y_k)
			+d_{A_{K,\delta}}(y_k,z)\\
			&\le \frac{1-\theta_k } {\sqrt{1-\delta}}r_k+
			\frac{  |z-y_k|}{\sqrt{1-\delta}}\\
			&\le \frac{  1-\theta_k/2}{\sqrt{1-\delta}} r_k
		\end{aligned}
		\]
		Since
		$$B\bigl(x, (1-\theta_k/2)r_k \bigr)\cap B\bigl(y_k, \theta_k r_k/2  \bigr)=\emptyset.$$
		Thus
		\begin{align}\label{lowerboung}
			\mathcal L^n\bigl(
			\overline B_{d_{A_{K,\delta}}}(x,t_k )
			\bigr)
			&\ge \mathcal L^n( B\bigl(x,  (1-\theta_k/2)r_k \bigr))+\mathcal L^n
			(B\bigl(y_k, \theta_k r_k/2  \bigr))\nonumber\\
			&= \alpha(n) [(1-\theta_k/2)^n+(\theta_k/2)^n]r_k^n
		\end{align}
		
		Observe that \eqref{eq:two-phase-upper-density} and (ii) give
		\begin{align*}
			\alpha(n)t_k^n+o(r_k^n)
			&\ge \mathcal H^n_{d_{A_{K,\delta}}}
			\bigl(\overline B_{d_{A_{K,\delta}}}(x,t_k )\bigr)\\
			&=
			(1-\delta)^{-n/2}
			\mathcal L^n\bigl(
			K\cap\overline B_{d_{A_{K,\delta}}}(x,t_k )
			\bigr)
			+
			\mathcal L^n\bigl(
			\overline B_{d_{A_{K,\delta}}}(x,t_k )\setminus K
			\bigr)\\
			&\ge (1-\delta)^{-n/2}
			\mathcal L^n\bigl(
			\overline B_{d_{A_{K,\delta}}}(x,t_k  )
			\bigr)-
			(1-\delta)^{-n/2}
			\mathcal L^n\bigl(
			\overline B_{d_{A_{K,\delta}}}(x,t_k )\setminus K
			\bigr).
		\end{align*}
		Since $x$ is a density point of $K$ and $|x-z|\le  d_{A_{K,\delta}}(x,z)$ implies
		$B_{d_{A_{K,\delta}}}(x,t_k )\subset B(x, t_k)$,
		noting $t_k\to 0$ we have
		$$(1-\delta)^{-n/2}
		\mathcal L^n\bigl(
		\overline B_{d_{A_{K,\delta}}}(x,t_k)\setminus K
		\bigr)\le (1-\delta)^{-n/2}
		\mathcal L^n\bigl(\overline B(x,t_k)\setminus K\bigr)
		=o(t_k^n).$$
		Since
		$$1\le \frac{t_k}{r_k}= \frac{1-\theta_k/2}{\sqrt{1-\delta}} \le \frac1{\sqrt{1-\delta}},$$
		we have $o(t_k^n)=o(r_k^n)$.
		Thus
		\begin{align}\label{upperboung}
			\alpha(n)(1-\delta)^{n/2} t_k^n+o(r_k^n)\ge
			\mathcal L^n\bigl(
			\overline B_{d_{A_{K,\delta}}}(x,t_k)
			\bigr).
		\end{align}
		
		Combining \eqref{upperboung} and \eqref{lowerboung}, we obtain
		$$ (1-\theta_k/2)^n+o(1)\ge (1-\theta_k/2)^n+(\theta_k/2)^n,$$
		that is, $\theta_k=o(1)$ as desired.
	\end{proof}
	
	\begin{proof}[  Proof of \textup{(iv)} $\Leftrightarrow$ \textup{(iii)} in Theorem~\ref{thm:1.2}]
		
		Assume that (iii) holds.  	Fix $x\in K$ at which \eqref{eq:two-phase-1} holds.
		Given $\varepsilon>0$, choose $r_\varepsilon(x)>0$ such that
		\[
		\sqrt{1-\delta}\,d_{A_{K,\delta}}(x,y)
		\ge(1-\varepsilon)|y-x|
		\qquad\text{whenever }|y-x|<r_\varepsilon(x).
		\]
		For any absolutely continuous curve $\gamma$ starting
		at $x$ with $\ell(\gamma)<r_\varepsilon(x)$, its endpoint
		satisfies $|\gamma(1)-x|\le\ell(\gamma)<r_\varepsilon(x)$.
		Thus \eqref{eq:two-phase-path-representation} gives
		\[
		\begin{aligned}
			\sqrt{1-\delta}\,\ell(\gamma)
			+\bigl(1-\sqrt{1-\delta}\bigr)\ell_K(\gamma)
			&\ge
			\sqrt{1-\delta}\,d_{A_{K,\delta}}(x,\gamma(1))\\
			& \ge
			(1-\varepsilon)|\gamma(1)-x| \ge
			|\gamma(1)-x|-\varepsilon\ell(\gamma).
		\end{aligned}
		\]
		This proves \eqref{eq:path-geometry}.

		On the other hand, assume that (iv) holds.
		Fix $x\in K$ at which \textup{(iv)} holds for every
		$\varepsilon>0$.
		Given $\varepsilon>0$, let $r_\varepsilon(x)>0$
		be the corresponding radius.
		In view of \eqref{eq:two-phase-distance-bounds},
		to prove \textup{(iii)}, it suffices to establish
		\begin{equation}\label{eq:two-phase-path-distance-lower-bound}
			d_{A_{K,\delta}}(x,y)
			\ge
			\left(
			\frac{1}{\sqrt{1-\delta}}
			-\frac{\varepsilon}{1-\delta}
			\right)|y-x|
		\end{equation}
		whenever $0<|y-x|<\sqrt{1-\delta}\,r_\varepsilon(x)$.
		
		Given any $y\in B(x,\sqrt{1-\delta}\,r_\varepsilon(x))$, fix  any absolutely continuous
		curve $\gamma$ from $x$ to $y$.
		If $\ell(\gamma)\ge |y-x|/\sqrt{1-\delta}$, then
		\[
		\ell(\gamma)
		+\bigl((1-\delta)^{-1/2}-1\bigr)\ell_K(\gamma)
		\ge \ell(\gamma)
		\ge \frac{|y-x|}{\sqrt{1-\delta}}.
		\]
		Otherwise, we have
		\[
		\ell(\gamma)
		<\frac{|y-x|}{\sqrt{1-\delta}}
		<r_\varepsilon(x).
		\]
		Thanks to \eqref{eq:path-geometry}, we get
		\[
		\begin{aligned}
			&\ell(\gamma)
			+\bigl((1-\delta)^{-1/2}-1\bigr)\ell_K(\gamma)\\
			&\quad=
			\frac{
				\sqrt{1-\delta}\,\ell(\gamma)
				+(1-\sqrt{1-\delta})\ell_K(\gamma)
			}{\sqrt{1-\delta}}\\
			&\quad\ge
			\frac{|y-x|-\varepsilon\ell(\gamma)}
			{\sqrt{1-\delta}}\\
			&\quad\ge
			\left(
			\frac{1}{\sqrt{1-\delta}}
			-\frac{\varepsilon}{1-\delta}
			\right)|y-x|.
		\end{aligned}
		\]
		Taking the infimum over $\gamma$ and then applying
		Lemma~\ref{lem:two-phase-path-representation}, we obtain
		\eqref{eq:two-phase-path-distance-lower-bound}.

	\end{proof}
	\section{Proof of Theorem~\ref{thm:1.3}}
	In the first two subsections, we let \(A\) be a diffusion with ellipticity constant \(L>1\).
	Obviously, we have  \begin{equation}\label{eq:diffusion-distance-comparison}
		L^{-1/2}|x-y|
		\le d_A(x,y)
		\le L^{1/2}|x-y|
		\qquad \forall x,y\in\mathbb R^n.
	\end{equation}
	and hence for all $u\in\lip(\R^n)$
	$$\frac1{\sqrt L} \lip_{d_A}u(x)\le | Du(x)|=\lip u(x)\le \sqrt L \lip_{d_A}u(x)\quad\mbox{for almost all} \ x\in\R^n.$$
	
	Recall the following  given by  \cite[Lemma~1, p.~105]{ksz}
	\begin{lem}\label{lem:gradient-slope-bound}
		For any $u\in\lip (\R^n) $ we have
		$|\sqrt ADu(x)|\le \lip_{d_A}u(x)\quad\mbox{for almost all} \ x\in\R^n.$
	\end{lem}
	
	\subsection{Differentiability of intrinsic distance function}
	To prove Theorem~\ref{thm:1.3}, we use the following two results of Kirchheim.
	The first is the following  differentiability of Lipschitz maps
	established by \cite[Theorem~2, p.~115]{Kirchheim1994}.
	Let $\ell^\infty(\R^n)$ denote the space of all functions $u:\R^n\to\R$
	with $$\|u\|_{\ell ^\infty(\R^n)}=\sup_{z\in\R^n}|u(z)|<\infty.$$
	A map
	\(
	F:
	\mathbb R^n
	\longrightarrow \ell^\infty(\mathbb R^n)
	\)  is Lipschitz if
	$$\|F(y)-F(z)\|_{\ell^\infty(\mathbb R^n) }\le C|y-z|\quad\forall y , z\in\R^n$$
	for some $C>0$.
	\begin{thm} \label{kirch}
		Assume that  the map
		\(
		F:
		\mathbb R^n
		\longrightarrow \ell^\infty(\mathbb R^n)
		\)  is Lipschitz.
		For almost all $x\in \R^n$, $F$ is differentiable along each direction $\xi\in\R^n$ in the sense that
		$$ {  D}_\xi[F](x)=\lim_{r\to0+}\frac1r\|F(x+r\xi )-F(x)\|_{\ell^\infty(\R^n)}\quad\forall \xi \in\R^n. $$
		Moreover, $D_\xi[F](x)$ is a semi-norm with respect to $\xi\in\mathbb R^n$,
		and
		$$ \|F(z )-F(y)\|_{\ell^\infty(\R^n)}-
		D_{y-z}[F](x)= o(|y-x|+|z-x|).$$

	\end{thm}

	Next is the  area formula of Kirchheim;
	see \cite[Definition~5 and Theorem~7]{Kirchheim1994}. %
	\begin{thm}
		\label{thm:kirchheim-area-formula}
		Let $F:\mathbb R^n\to\ell^\infty(\mathbb R^n)$
		be a Lipschitz map as in Theorem 4.2.
		For any measurable set
		$E\subset\mathbb R^n$,
		\begin{equation}\label{eq:kirchheim-area-bilip}
			\int_E\mathcal J({  D}_{\bullet }[F](x))\,dx
			=
			\int_{\ell^\infty(\mathbb R^n)}
			\#\bigl(E\cap F^{-1}(z)\bigr)
			\,d\mathcal H^n_{\ell^\infty}(z),
		\end{equation}
		where
		\[
		\mathcal J(D_{ \bullet }[F](x))
		:=
		n\alpha(n)
		\left(
		\int_{S^{n-1}}
		\bigl(D_\omega[F](x)\bigr)^{-n}\,d\sigma(\omega)
		\right)^{-1}.
		\]
	\end{thm}

	For the given diffusion \(A\), consider the map
	\(
	F_A :
	\mathbb R^n
	\longrightarrow \ell ^\infty(\mathbb R^n)
	\) given by
	$F_A(y)=h_{A,y}$, where
	$$h_{A,y}(z)=d_A(y,z)-d_A(0,z)\quad\forall z\in\R^n.$$
	The triangle inequality  tells that $h_{A,y}\in \ell^\infty(\R^n)$
	with 	\[
	\|h_{A,y}\|_{\ell^\infty(\R^n)}=\sup_{z\in\R^n}| h_{A,y}(z)|= d_A(y,0)\le \sqrt L|y|.
	\]
	For all $y,z\in\mathbb R^n$, the triangle inequality gives
	\[
	\begin{aligned}
		\|F_A(y)-F_A(z)\|_{\ell^\infty(\mathbb R^n)}
		&=\sup_{w\in\mathbb R^n}
		|d_A(y,w)-d_A(z,w)|= d_A(y,z)
		\le \sqrt L\,|y-z|.
	\end{aligned}
	\]
	Thus $F_A$ is $\sqrt L$-Lipschitz.  According Theorem~\ref{kirch},
	for almost all $x\in\R^n$, $F_A$ is
	differentiable along each direction. Write
	$$ N_{A,x}(\xi)=D_\xi[F_A](x).$$
	Denote by $E_{A,0}$ the set where  $F_A$ is not differentiable in above sense.
	
	We have the following property.
	
	\begin{lem}	\label{lem:metric-differential-general-1}
		For almost all $x\in \mathbb R^n$,  we have
		$N_{A,x}$  is norm on $\R^n$ with
		$$    L^{-1/2}|\xi|\le  N_{A,x}(\xi)\le \sqrt L|\xi |\quad\forall \xi\in\R^n $$
		and moreover,
		\begin{equation}
			\label{eq:general-metric-tangent}
			\lim_{r\to0^+}\sup_{\xi \in S^{n-1}}
			\left|
			\frac{d_A(x,x+r\xi )}r-N_{A,x}(\xi)
			\right|=0.
		\end{equation}
	\end{lem}
	\begin{proof}
		By Theorem \ref{kirch},  for almost all $x\in \R^n$ one has
		$$ \|F_A(x+ \xi)-F_A(x)\|_{\ell^\infty(\R^n)}-
		N_{A,x}(\xi) = o(|\xi|)\ \mbox{as}\ |\xi|\to 0.$$
		This together with the homogeneity of \(N_{A,x}\) implies that
		\begin{equation}\label{FN}
			\lim_{r\to0+}\sup_{\xi\in S^{n-1}}\left|\frac1r\|F_A(x+r\xi )-F_A(x)\|_{\ell^\infty(\R^n)}- N_{A,x}(\xi) \right|=0 .
		\end{equation}
		To conclude \eqref {eq:general-metric-tangent}, it suffices to prove
		\begin{equation}\label{FNd} \| F_A(x+r\xi)-F_A(x)\|_{{\ell^\infty(\R^n)}}    = d_A(x+r\xi,x).
		\end{equation}
		To see this, note that
		\begin{align*} \| F_A(x+r\xi)-F_A(x)\|_{{\ell^\infty(\R^n)}}&=\sup_{z\in\R^n}
			|h_{A,x+r\xi}(z)- h_{A,x }(z)|\\
			&
			=\sup_{z\in\R^n} |d_A(x+r\xi,z)-  d_A(x,z)|.
		\end{align*}
		Thus
		$$  \| F_A(x+r\xi)-F_A(x)\|_{{\ell^\infty(\R^n)}}      \ge d_A(x+r\xi,x)$$
		On the other hand, the triangle inequality tells  that
		$$|d_A(x+r\xi,z)-  d_A(x,z)|\le d_A(x+r\xi,x)$$
		and hence $$  \| F_A(x+r\xi)-F_A(x)\|_{{\ell^\infty(\R^n)}}      \le d_A(x+r\xi,x).$$
		Thus  \eqref{FNd} holds.
		
		Finally, since
		$$(\sqrt L)^{-1}\le \frac{d_A(x,x+r\xi)}r\le \sqrt L\quad\forall \xi\in S^{n-1}
		, r>0,$$
		we have
		$$(\sqrt L)^{-1}\le N_{A,x}(\xi)\le \sqrt L\quad \forall \xi\in S^{n-1}. $$
		This together with the  homogeneity
		implies
		\[
		(\sqrt L)^{-1}|\xi |
		\le N_{A,x}(\xi )
		\le\sqrt L|\xi |
		\qquad(\xi\in\mathbb R^n).
		\]
		In particular, \(N_{A,x}\) is a norm.
		
	\end{proof}

	Given a Banach norm \(\|\cdot\|\) on $\mathbb R^n$,
	denote by \(\|\cdot \|^*\) the dual norm of \(\|\cdot\|\),
	that is,
	$$\|\xi \|^*=\sup\{\xi\cdot x|\|x\|<1\}\forall \xi\in\R^n.$$
	Moreover, for convenience, given any $\xi\in\mathbb R^n$ we
	set $$\ell_\xi(x)=\xi\cdot x\quad\forall x\in\mathbb R^n$$
	Set
	\[ 	\mathcal B_{N_{A,x}}:=\{z\in\mathbb R^n:N_{A,x}(z)<1\}.\]

	\begin{lem}	\label{lem:metric-differential-general}
		For almost all $x\in \R^n$, we have
		\begin{equation}
			\label{eq:general-affine-dual}
			\lip_{d_A}\ell_\xi(x)=N_{A,x}^*(\xi)\quad\forall \xi\in\R^n
		\end{equation}
		and hence
		\begin{equation}
			\label{eq:general-norm-comparison}
			N_{A,x}(\xi)
			\le|\sqrt{A(x)^{-1}}\,\xi|,
		\end{equation}
	\end{lem}
	
	\begin{proof}
		We first prove \eqref{eq:general-affine-dual}.
		For any $\xi\in\R^n$, observe that
		\[
		\lip_{d_A}\ell _\xi(x)
		=\limsup_{h\to0 }\frac{|\xi\cdot h|}{d_A(x,x+h)}
		=
		\limsup_{r\to0^+}
		\sup_{w\in S^{n-1}}
		\frac{|\xi\cdot w|}{d_A(x,x+rw)/r}.
		\]
		Since
		$$ d_A(x,x+rw)/r\ge (\sqrt L)^{-1},\quad N_{A,x}(w)\ge (\sqrt L)^{-1}$$
		we obtain
		\[
		\begin{aligned}
			&\limsup_{r\to0+}\sup_{w\in S^{n-1}}
			\left|
			\frac{|\xi\cdot w|}{d_A(x,x+rw)/r}
			-
			\frac{|\xi\cdot w|}{N_{A,x}(w)}
			\right| \\
			&\le
			L|\xi|\limsup_{r\to0+}
			\sup_{w\in S^{n-1}}
			\left|
			\frac{d_A(x,x+rw)}r-N_{A,x}(w)
			\right|=0.
		\end{aligned}
		\]
		It then follows that
		\[
		\lip_{d_A}\ell_\xi(x)
		=
		\sup_{w\in S^{n-1}}
		\frac{|\xi\cdot w|}{N_{A,x}(w)}
		=
		N_{A,x}^*(\xi).
		\]
		
		Next we prove \eqref{eq:general-norm-comparison}.  It suffices to prove
		\begin{equation}\label{NARn}
			|\sqrt{A(x)}\,\xi|
			\le N^\ast _{A,x}(\xi)
			\qquad  \forall \xi\in \mathbb R^n
		\end{equation}
		for almost all $x\in \R^n$.
		Indeed, by this and duality,
		\[
		\begin{aligned}
			N_{A,x}(\xi)
			&=
			\sup_{N_{A,x}^*(v)\le1}|\xi\cdot v|
			\le
			\sup_{|\sqrt{A(x)}\, v|\le1}|\xi\cdot v|
			=
			|\sqrt{A(x)^{-1}}\,\xi|.
		\end{aligned}
		\]
		
		To see \eqref{NARn}, by continuity,  we only need to prove
		\begin{equation}\label{NAQn}
			|\sqrt{A(x)}\,\xi|
			\le  N^\ast _{A,x}(\xi)
			\qquad  \forall \xi\in \mathbb Q^n,
		\end{equation}
		for almost all $x\in \R^n$.
		To this end, denote by $E_0$ where  \eqref{eq:general-affine-dual} fails.
		For any  $\xi\in \mathbb Q^n$, applying Lemma~\ref{lem:gradient-slope-bound}	to \(\ell_\xi\), we obtain
		\[
		|\sqrt{A(x)}\,\xi|
		\le
		\lip_{d_A}\ell _\xi(x)
		\qquad\text{for all  }x\in\R^n\setminus E_\xi .
		\]
		where $E_\xi$ is a null set. Thus
		\[
		|\sqrt{A(x)}\,\xi|\le
		\lip_{d_A}\ell _\xi(x)
		\le  N^\ast _{A,x}(\xi)
		\qquad\text{for all  }x\in\R^n\setminus (E_\xi\cup E_0).
		\]
		Writing $ E= E_0\cup (\cup_{\xi\in \mathbb Q^n} E_\xi) $,
		we  know that $E$ is a null set and \eqref{NAQn} holds
		for all $x\in\R^n\setminus E$.
	\end{proof}

	\begin{lem}\label{lem:general-volume-formula}
		For every Lebesgue measurable set $E\subset\mathbb R^n$,
		\begin{equation}\label{eq:general-volume-formula}
			\mathcal H^n_{d_A}(E)
			=
			\int_E\mathcal J(N_{A,x})\,dx
			=
			\int_E
			\frac{\alpha(n)}{|\mathcal B_{N_{A,x}}|}\,dx,
		\end{equation}
	\end{lem}
	
	\begin{proof}
		By \eqref{FNd}, the map
		$F_A:\mathbb R^n\to\ell^\infty(\mathbb R^n)$
		is injective and preserves the intrinsic distance.
		Thus
		\[
		\#\bigl(E\cap F_A^{-1}(z)\bigr)
		=
		\mathbf 1_{F_A(E)}(z).
		\]
		For almost every $x\in\mathbb R^n$, polar coordinates give
		\[
		\begin{aligned}
			|\mathcal B_{N_{A,x}}|
			&=
			\int_{S^{n-1}}
			\int_0^{N_{A,x}(\omega)^{-1}}
			t^{n-1}\,dt\,d\sigma(\omega)\\
			&=
			\frac1n\int_{S^{n-1}}
			N_{A,x}(\omega)^{-n}\,d\sigma(\omega).
		\end{aligned}
		\]
		Hence
		\[
		\mathcal J(N_{A,x})
		=
		n\alpha(n)
		\left(
		\int_{S^{n-1}}
		N_{A,x}(\omega)^{-n}\,d\sigma(\omega)
		\right)^{-1}
		=
		\frac{\alpha(n)}{|\mathcal B_{N_{A,x}}|}.
		\]
		Applying \eqref{eq:kirchheim-area-bilip} and using
		the preservation of Hausdorff measure under $F_A$,
		we obtain
		\[
		\mathcal H^n_{d_A}(E)
		=
		\mathcal H^n_{\ell^\infty}(F_A(E))
		=
		\int_E\mathcal J(N_{A,x})\,dx
		=
		\int_E
		\frac{\alpha(n)}{|\mathcal B_{N_{A,x}}|}\,dx.
		\]
		This proves \eqref{eq:general-volume-formula}.
	\end{proof}
	
	\begin{lem}\label{lem:general-volume-density-rigidity}
		For almost all $x\in\mathbb R^n$,
		$|\mathcal B_{N_{A,x}}|= \alpha(n) \sqrt{\det A(x)}$
		if and only if	$N_{A,x}(v)=|\sqrt{A(x)^{-1}}v|$
		for all $v\in\mathbb R^n$.
		
	\end{lem}
	\begin{proof} Let $x\in \R^n$ such that    $N_{A,x}$ is a norm,
		and \eqref{eq:general-norm-comparison} holds.
		By Lemmas~\ref{lem:metric-differential-general-1}
		and~\ref{lem:metric-differential-general}, the collection of such $x$ has full measure.
		
		If $N_{A,x}(v)=|\sqrt{A(x)^{-1}}v|$
		for all $v\in\mathbb R^n$, then
		\(
		\mathcal B_{N_{A,x}}=\sqrt{A(x)}B(0,1)\) and hence
		$|\mathcal B_{N_{A,x}}|=\alpha(n)\sqrt{\det A(x)}$
		as desired.

		Conversely, suppose that  $|\mathcal B_{N_{A,x}}|
		=\alpha(n)\sqrt{\det A(x)}$.
		By  \eqref{eq:general-norm-comparison},
		$	N_{A,x}(v)\le |\sqrt{A(x)^{-1}}v|$ for all $v\in\mathbb R^n$,
		and hence
		$\sqrt{A(x)}B(0,1)\subset\mathcal B_{N_{A,x}}$.
		Suppose that
		$N_{A,x}(v)<|\sqrt{A(x)^{-1}}v|$ for some nonzero $v$.
		By homogeneity, choose $t>0$ such that
		\[
		N_{A,x}(tv)<1<|\sqrt{A(x)^{-1}}tv|.
		\]
		We have
		\(
		\mathcal B_{N_{A,x}}
		\setminus \sqrt{A(x)}\overline{  B(0,1)}
		\)
		is a nonempty open set and has positive Lebesgue measure.
		Thus
		\[
		|\mathcal B_{N_{A,x}}|
		>
		|\sqrt{A(x)}B(0,1)|
		=\alpha(n)\sqrt{\det A(x)},
		\]
		which is contradiction.
	\end{proof}
	
	\subsection{Proof of Theorem~\ref{thm:1.3}}
	\begin{proof}[Proof of \emph{ \textup{(i)} $\Leftrightarrow$ \textup{(iii)}} in Theorem~\ref{thm:1.3}]
		First, assume (i) holds.
		For each $\xi\in\mathbb Q^n$, applying assumption
		\textup{(i)} to $\ell_\xi(y)=\xi\cdot y$, we have
		\[
		\lip_{d_A}\ell_\xi(x)=|\sqrt{A(x)}\,\xi|
		\quad\mbox{for almost all }x\in\mathbb R^n.
		\]
		Since $\mathbb Q^n$ is countable, for almost all
		$x\in\mathbb R^n$ we have
		\[
		\lip_{d_A}\ell_\xi(x)=|\sqrt{A(x)}\,\xi|
		\quad\mbox{for all }\xi\in\mathbb Q^n.
		\]
		
		On the other hand,
		Lemma~\ref{lem:metric-differential-general} tells that
		for almost all $x\in\mathbb R^n$, we have
		\[
		\lip_{d_A}\ell_\xi(x)=N_{A,x}^*(\xi)
		\quad\mbox{for all }\xi\in\mathbb R^n.
		\]
		Thus $N_{A,x}^*(\xi)=|\sqrt{A(x)}\,\xi|$
		for all $\xi\in\mathbb Q^n$ and hence by continuity,
		for all $\xi\in\mathbb R^n$.
		By duality,
		$N_{A,x}(\xi)=|\sqrt{A(x)^{-1}}\,\xi|$
		for all $\xi\in\mathbb R^n$.
		By Lemma~\ref{lem:metric-differential-general-1},
		we get \textup{(iii)}.

		Below assume (iii) holds.
		Given any $u\in\lip(\mathbb R^n)$, by the classical
		Rademacher theorem, $u$ is differentiable almost
		everywhere.
		At any differentiability point $x$ of $u$ we have
		\[
		u(x+h)-u(x)-Du(x)\cdot h=o(|h|).
		\]
		Thus
		$$
		\lip_{d_A}u(x)
		=\limsup_{h\to0}
		\frac{|u(x+h)-u(x)|}{d_A(x,x+h)}
		=\limsup_{h\to0}
		\frac{|Du(x)\cdot h|}{d_A(x,x+h)}
		=\lip_{d_A}\ell_\xi(x),
		$$
		where $\ell_\xi(h)=\xi\cdot h$ with $\xi=Du(x)$.
		Applying Lemma~\ref{lem:metric-differential-general},
		for almost all differentiability points $x$ we obtain
		\[
		\lip_{d_A}u(x)
		=\lip_{d_A}\ell_\xi(x)
		=N_{A,x}^*(\xi)
		=N_{A,x}^*(Du(x)).
		\]
		To get \textup{(i)}, it suffices to prove that
		for almost all $x\in\mathbb R^n$ one has
		\begin{equation}\label{NAXA}
			N_{A,x}^*(\xi)=|\sqrt{A(x)}\,\xi|
			\quad\forall\xi\in\mathbb R^n.
		\end{equation}
		
		To see \eqref{NAXA}, observe that the assumption \textup{(iii)} implies
		\[
		\lim_{r\to0^+}\frac{d_A(x,x+r\xi)}r
		=|\sqrt{A(x)^{-1}}\,\xi|
		\quad\forall\xi\in\mathbb R^n
		\]
		for almost all $x\in\mathbb R^n$.
		On the other hand,
		Lemma~\ref{lem:metric-differential-general-1} gives
		\[
		\lim_{r\to0^+}\frac{d_A(x,x+r\xi)}r
		=N_{A,x}(\xi)
		\quad\forall\xi\in S^{n-1}
		\]
		for almost all $x\in\mathbb R^n$.
		Thus for almost all $x\in\mathbb R^n$ we have
		\[
		|\sqrt{A(x)^{-1}}\,\xi|=N_{A,x}(\xi)
		\quad\forall\xi\in\mathbb R^n,
		\]
		and hence \eqref{NAXA} via duality.
		
	\end{proof}
	
	\begin{proof}[Proof of \emph{\textup{(iii)} $\Leftrightarrow$ \textup{(ii)} in Theorem~\ref{thm:1.3}.}]

		Assume (iii) holds.  By (iii) and
		\eqref{eq:general-metric-tangent}, we  have
		\[
		N_{A,x}(v)=|\sqrt{A(x)^{-1}}\,v|
		\qquad \forall \ v\in\mathbb R^n
		\]
		for almost all $x\in\mathbb R^n$.
		Lemma~\ref{lem:general-volume-density-rigidity}
		therefore gives
		\[
		\frac{\alpha(n)}{|\mathcal B_{N_{A,x}}|}
		=\frac{1}{\sqrt{\det A(x)}}
		\qquad\text{for almost all }x\in\mathbb R^n.
		\]
		By \eqref{eq:general-volume-formula}, we obtain
		\[
		\mathcal H^n_{d_A}(E)
		=
		\int_E\frac{\alpha(n)}{|\mathcal B_{N_{A,x}}|}\,dx
		=
		\int_E\frac{1}{\sqrt{\det A(x)}}\,dx
		\]
		for every Borel set $E\subset\mathbb R^n$.
		This proves \textup{(ii)}.

		Below assume that (ii) holds.
		By \eqref{eq:general-volume-formula},
		$\alpha(n)/|\mathcal B_{N_{A,x}}|$
		is the density of $\mathcal H^n_{d_A}$ with respect to
		Lebesgue measure.
		By \textup{(ii)} and uniqueness of
		Radon--Nikodym densities,
		\[
		\frac{\alpha(n)}{|\mathcal B_{N_{A,x}}|}
		=
		\frac{1}{\sqrt{\det A(x)}}
		\qquad\text{for almost every }x\in\mathbb R^n.
		\]
		It follows from
		Lemma~\ref{lem:general-volume-density-rigidity} that
		\[
		N_{A,x}(v)=|\sqrt{A(x)^{-1}}\,v|
		\qquad \forall v\in\mathbb R^n
		\]
		for almost all $x\in\mathbb R^n$.
		Substituting this identity into
		\eqref{eq:general-metric-tangent} proves \textup{(iii)}.
	\end{proof}
	\begin{proof}[Proof of \emph{\textup{(iii)} $\Leftrightarrow$ \textup{(iv)} in Theorem~\ref{thm:1.3}.}]
		Obviously, \textup{(iii)} $\Rightarrow$ \textup{(iv)}.
		
		Assume that \textup{(iv)} holds. By \textup{(iv)} and
		Lemma~\ref{lem:metric-differential-general-1}, one has
		$N_{A,x}(\xi)=|\sqrt{A(x)^{-1}}\,\xi|$ for all
		$\xi\in\mathbb R^n$ and almost all $x\in\mathbb R^n$.
		Using this and Lemma~\ref{lem:metric-differential-general-1}
		again, we get \textup{(iii)}.
	\end{proof}
	\begin{proof}[Proof of \emph{\textup{(iii)} $\Leftrightarrow$ \textup{(v)} in Theorem~\ref{thm:1.3}.}]
		Assume \textup{(iii)} holds. Fix $x\in\mathbb R^n$ at which
		\eqref{eq:tangency} holds, and let $\gamma$ be any curve
		as in \textup{(v)}. By \eqref{eq:tangency}, we have
		\begin{equation}\label{eq:diffusion-distance-expansion}
			d_A(x,x+h)
			=
			\left|\sqrt{A^{-1}(x)}\,h\right|+o(|h|),
			\qquad h\to0.
		\end{equation}
		Since $\gamma$ is differentiable at $0$,
		\[
		\gamma(t)-x=t\dot\gamma(0)+o(|t|),
		\]
		and hence $|\gamma(t)-x|=O(|t|)$ as $t\to0$.
		Taking $h=\gamma(t)-x$ in \eqref{eq:diffusion-distance-expansion},
		we obtain
		\[
		\begin{aligned}
			d_A(x,\gamma(t))
			&=
			\left|\sqrt{A^{-1}(x)}\,(\gamma(t)-x)\right|+o(|t|)\\
			&=
			|t|\left|\sqrt{A^{-1}(x)}\,\dot\gamma(0)\right|+o(|t|).
		\end{aligned}
		\]
		Dividing by $|t|$ and letting $t\to0$ gives
		\eqref{eq:diffusion-curve-speed}.
		
		Below, assume \textup{(v)} holds, and fix
		$x\in\mathbb R^n$ at which it holds.
		By \eqref{eq:diffusion-distance-comparison}, for every
		$\omega\in S^{n-1}$ the curve $\gamma(t)=x+t\omega$
		is Lipschitz with respect to $d_A$.
		Applying \eqref{eq:diffusion-curve-speed} to this curve,
		we obtain
		\begin{equation}\label{eq:diffusion-directional-limit}
			\lim_{r\downarrow0}\frac{d_A(x,x+r\omega)}{r}
			=
			\left|\sqrt{A^{-1}(x)}\,\omega\right|,
			\qquad \omega\in S^{n-1}.
		\end{equation}
		
		By the triangle inequality and
		\eqref{eq:diffusion-distance-comparison}, for $r>0$ and
		$\omega,\omega'\in S^{n-1}$,
		\[
		\left|
		\frac{d_A(x,x+r\omega)}{r}
		-
		\frac{d_A(x,x+r\omega')}{r}
		\right|
		\le
		\frac{d_A(x+r\omega,x+r\omega')}{r}
		\le \sqrt L\,|\omega-\omega'|.
		\]
		Letting $r\downarrow0$ and using
		\eqref{eq:diffusion-directional-limit}, we obtain
		\[
		\left|
		\left|\sqrt{A^{-1}(x)}\,\omega\right|
		-
		\left|\sqrt{A^{-1}(x)}\,\omega'\right|
		\right|
		\le \sqrt L\,|\omega-\omega'|.
		\]
		
		For any $\eta>0$, by compactness of $S^{n-1}$, choose
		$\omega_1,\ldots,\omega_N\in S^{n-1}$ such that
		$S^{n-1}\subset\bigcup_{j=1}^N B(\omega_j,\eta)$.
		For every $\omega\in S^{n-1}$, choose $j$ such that
		$|\omega-\omega_j|<\eta$. Then
		\[
		\begin{aligned}
			&\left|
			\frac{d_A(x,x+r\omega)}{r}
			-\left|\sqrt{A^{-1}(x)}\,\omega\right|
			\right|\\
			&\qquad\le
			\left|
			\frac{d_A(x,x+r\omega)}{r}
			-\frac{d_A(x,x+r\omega_j)}{r}
			\right|\\
			&\qquad\quad+
			\left|
			\frac{d_A(x,x+r\omega_j)}{r}
			-\left|\sqrt{A^{-1}(x)}\,\omega_j\right|
			\right|\\
			&\qquad\quad+
			\left|
			\left|\sqrt{A^{-1}(x)}\,\omega_j\right|
			-\left|\sqrt{A^{-1}(x)}\,\omega\right|
			\right|\\
			&\qquad\le
			\left|
			\frac{d_A(x,x+r\omega_j)}{r}
			-\left|\sqrt{A^{-1}(x)}\,\omega_j\right|
			\right|
			+2\sqrt L\,|\omega-\omega_j|.
		\end{aligned}
		\]
		Taking the supremum over $\omega\in S^{n-1}$ gives
		\[
		\sup_{\omega\in S^{n-1}}
		\left|
		\frac{d_A(x,x+r\omega)}{r}
		-\left|\sqrt{A^{-1}(x)}\,\omega\right|
		\right|
		\le
		\max_{1\le j\le N}
		\left|
		\frac{d_A(x,x+r\omega_j)}{r}
		-\left|\sqrt{A^{-1}(x)}\,\omega_j\right|
		\right|
		+2\sqrt L\,\eta.
		\]
		By \eqref{eq:diffusion-directional-limit}, the maximum over
		the finitely many directions tends to zero as $r\downarrow0$.
		Taking the limit superior as $r\downarrow0$ and then letting
		$\eta\downarrow0$ gives \eqref{eq:tangency}.
	\end{proof}

	\begin{rem}\rm
		Conditions~\textup{(i)} and~\textup{(v)} of Theorem~\ref{thm:1.3}
		admit the following equivalent formulations, respectively.
		
		\smallskip
		\noindent
		\textup{(i$^\prime$)}
		For every $u\in\lip_{\loc}(\R^n)$, we have
		$\lip_{d_A}u=|\sqrt A\,Du|$ almost everywhere in $\R^n$.
		
		Clearly, \textup{(i$^\prime$)} implies \textup{(i)}.
		Conversely, assume \textup{(i)} and fix $u\in\lip_{\loc}(\R^n)$.
		For each $k\in\mathbb N$, let $\widetilde u_k\in\lip(\R^n)$
		be a McShane extension of $u|_{B(0,k)}$ to $\R^n$.
		Since $\widetilde u_k=u$ on $B(0,k)$, their pointwise slopes
		agree on $B(0,k)$ and their gradients agree almost everywhere
		there. Applying \textup{(i)} to $\widetilde u_k$ gives
		$\lip_{d_A}u=|\sqrt A\,Du|$ almost everywhere in $B(0,k)$.
		Taking the union over $k\in\mathbb N$ proves \textup{(i$^\prime$)}.
		
		\medskip
		\noindent
		\textup{(v$^\prime$)}
		For almost every $x\in\R^n$, for every $\varepsilon>0$ and
		every absolutely continuous curve
		$\gamma:(-\varepsilon,\varepsilon)\to\R^n$ with $\gamma(0)=x$
		that is differentiable at $0$, we have
		\[
		\lim_{t\to0}\frac{d_A(\gamma(t),x)}{|t|}
		=
		\bigl|\sqrt{A^{-1}(x)}\,\dot\gamma(0)\bigr|.
		\]
		
		Every Lipschitz curve is absolutely continuous, so
		\textup{(v$^\prime$)} implies \textup{(v)}.
		Conversely, assume \textup{(v)} and fix a point $x$ at which
		\eqref{eq:diffusion-curve-speed} holds for every Lipschitz curve
		as in \textup{(v)}. Given a curve $\gamma$ as in
		\textup{(v$^\prime$)} based at $x$, set
		$\ell(t):=x+t\dot\gamma(0)$. Since $\gamma$ is differentiable
		at $0$, we have $\gamma(t)-\ell(t)=o(|t|)$.
		By the triangle inequality and the upper bound in
		\eqref{eq:diffusion-distance-comparison}, we have
		\[
		\bigl|d_A(\gamma(t),x)-d_A(\ell(t),x)\bigr|
		\le d_A(\gamma(t),\ell(t))
		\le L^{1/2}|\gamma(t)-\ell(t)|
		=o(|t|).
		\]
		Dividing both sides by $|t|$, letting $t\to0$, and applying
		\eqref{eq:diffusion-curve-speed} to $\ell$, we obtain
		\[
		\lim_{t\to0}\frac{d_A(\gamma(t),x)}{|t|}
		=
		\lim_{t\to0}\frac{d_A(\ell(t),x)}{|t|}
		=
		\bigl|\sqrt{A^{-1}(x)}\,\dot\gamma(0)\bigr|.
		\]
		This proves \textup{(v$^\prime$)}.
	\end{rem}
	\subsection{Local diffusions}
	In this subsection, we show that the equivalences in
	Theorem~\ref{thm:1.3} hold for every local diffusion $A$.
	\label{subsec:locally-uniformly-elliptic-diffusions}
	We call a measurable symmetric matrix  $A$ on $\R^n$
	a \emph{local diffusion} if, for each $m\in\mathbb N$, there
	exists $\lambda_m\in(0,1]$ such that, for almost every
	$x\in B(0,m)$,
	\begin{equation}\label{eq:diffusion-local-ellipticity}
		\lambda_m|\xi|^2
		\le \langle A(x)\xi,\xi\rangle
		\le \lambda_m^{-1}|\xi|^2
		\qquad\text{for all }\xi\in\R^n.
	\end{equation}As before, the intrinsic distance associated with $A$ is given by
	\[
	d_A(x,y)
	:=
	\sup\left\{
	|u(x)-u(y)| :
	u\in\lip_{\loc}(\R^n),\
	|\sqrt A\,Du|\le 1 \ \text{a.e. in }\R^n
	\right\},
	\qquad x,y\in\R^n.
	\]
	By Lemma~\ref{lem:local-coordinate-distance-comparison} with $g=A^{-1}$,
	for every $m\in\mathbb N$ we have
	\begin{equation}\label{eq:local-diffusion-distance-comparison}
		\sqrt{\lambda_{3m}}\,|x-y|
		\le d_A(x,y)
		\le \frac{|x-y|}{\sqrt{\lambda_m}},
		\qquad x,y\in B(0,m).
	\end{equation}
	\begin{lem}\label{lem:coordinate-distance-localization-A}
		Let $A$ be a local diffusion on $\R^n$.
		For $m\in\mathbb N$ and $z\in B(0,m)$, set
		\[
		r_{z,m}:=\frac{\lambda_m^2}{4}(m-|z|),
		\]
		where $\lambda_m$ is as in \eqref{eq:diffusion-local-ellipticity}.
		Then, for every $0<r<r_{z,m}$ and all $x,y\in B(z,r)$,
		\begin{align}
			d_A(x,y)
			&=\sup\bigl\{|f(x)-f(y)|: f\in\operatorname{Lip}_{\mathrm{loc}}(\R^n), \operatorname{supp}f\subset B_{d_A}(z,3r/\lambda_m^{3/2}), |\sqrt A\,Df|\le 1\ \text{a.e.}\bigr\}
			\label{eq:coordinate-distance-localization-metric-ball-A}\\
			&=\sup\bigl\{|f(x)-f(y)|: f\in\operatorname{Lip}_{\mathrm{loc}}(\R^n), \operatorname{supp}f\subset B(z,3r/\lambda_m), |\sqrt A\,Df|\le 1\ \text{a.e.}\bigr\}.
			\label{eq:coordinate-distance-localization-euclidean-ball-A}
		\end{align}
	\end{lem}
	\begin{proof}
		Fix $m\in\mathbb N$, $z\in B(0,m)$,
		$0<r<r_{z,m}$, and $x,y\in B(z,r)$.
		The inequalities ``$\ge$'' are immediate.
		For the reverse inequalities ``$\le$'', we claim that for any
		$u\in\operatorname{Lip}_{\mathrm{loc}}(\mathbb R^n)$
		with $|\sqrt A\,Du|\le1$
		almost everywhere in $\mathbb R^n$, there exists
		$f_u\in\operatorname{Lip}_{\mathrm{loc}}(\mathbb R^n)$
		with $|\sqrt A\,Df_u|\le1$
		almost everywhere in $\mathbb R^n$ such that
		\[
		f_u=u-u(z)\quad\text{on }B(z,r),
		\]
		and
		\[
		\operatorname{supp}f_u
		\subset
		B\left(z,\frac{3r}{\lambda_m}\right)
		\cap
		B_{d_A}\left(z,\frac{3r}{\lambda_m^{3/2}}\right).
		\]
		
		Assume this claim holds for the moment.
		Since $x,y\in B(z,r)$, we have
		\[
		|f_u(x)-f_u(y)|=|u(x)-u(y)|.
		\]
		By the definition of $d_A$, we obtain
		\[
		\begin{aligned}
			d_A(x,y)
			&=\sup\left\{
			|u(x)-u(y)|:
			u\in\operatorname{Lip}_{\mathrm{loc}}(\mathbb R^n),\
			|\sqrt A\,Du|\le1\ \text{a.e.}
			\right\}\\
			&=\sup\left\{
			|f_u(x)-f_u(y)|:
			u\in\operatorname{Lip}_{\mathrm{loc}}(\mathbb R^n),\
			|\sqrt A\,Du|\le1\ \text{a.e.}
			\right\}\\
			&\le\sup\left\{
			|f(x)-f(y)|:
			f\in\operatorname{Lip}_{\mathrm{loc}}(\mathbb R^n),
			\operatorname{supp}f\subset
			B_{d_A}\!\left(z,\frac{3r}{\lambda_m^{3/2}}\right),
			|\sqrt A\,Df|\le1\ \text{a.e.}
			\right\}.
		\end{aligned}
		\]
		The second follows similarly using
		$\operatorname{supp}f_u\subset B(z,3r/\lambda_m)$.
		
		To prove the claim, define
		\[
		h(w):=\sqrt{\lambda_m}\,
		\max\left\{\frac{2r}{\lambda_m}-|w-z|,0\right\},
		\qquad w\in\mathbb R^n.
		\]
		Since $2r/\lambda_m<m-|z|$,
		\[
		\operatorname{supp}h
		=
		\overline B\left(z,\frac{2r}{\lambda_m}\right)
		\subset B(0,m).
		\]
		Moreover, $|Dh|\le\sqrt{\lambda_m}$
		almost everywhere, so ellipticity gives
		\[
		|\sqrt A\,Dh|^2
		\le\frac{|Dh|^2}{\lambda_m}
		\le1
		\qquad\text{almost everywhere in }B(0,m).
		\]
		Furthermore, $|\sqrt A\,Dh|=0$
		almost everywhere in $\mathbb R^n\setminus B(0,m)$.
		Thus
		\[
		|\sqrt A\,Dh|\le1
		\qquad\text{almost everywhere in }\mathbb R^n.
		\]
		
		Now define
		\[
		f_u:=\max\{-h,\min\{u-u(z),h\}\}.
		\]
		Then $f_u\in\operatorname{Lip}_{\mathrm{loc}}(\mathbb R^n)$
		and $\operatorname{supp}f_u\subset\operatorname{supp}h$.
		Moreover, $Df_u$ agrees almost everywhere with one of
		$Du$, $Dh$, and $-Dh$.
		Hence
		\[
		|\sqrt A\,Df_u|
		\le
		\max\left\{|\sqrt A\,Du|,|\sqrt A\,Dh|\right\}
		\le1
		\qquad\text{almost everywhere in }\mathbb R^n.
		\]
		
		To see that $f_u=u-u(z)$ on $B(z,r)$,
		note that the assumption on $u$ and ellipticity imply
		\[
		|Du|\le\frac1{\sqrt{\lambda_m}}
		\qquad\text{almost everywhere in }B(0,m).
		\]
		Since $B(0,m)$ is convex, for every $w\in B(z,r)$,
		\[
		\begin{aligned}
			|u(w)-u(z)|
			&\le\frac{|w-z|}{\sqrt{\lambda_m}}
			<\frac r{\sqrt{\lambda_m}}\\
			&\le
			\sqrt{\lambda_m}\left(\frac{2r}{\lambda_m}-r\right)
			<h(w).
		\end{aligned}
		\]
		Thus, by the definition of $f_u$, we obtain
		\[
		f_u(w)=u(w)-u(z),
		\qquad w\in B(z,r).
		\]
		
		It remains to verify the support conditions.
		For every $w\in\operatorname{supp}f_u
		\subset\operatorname{supp}h$,
		\[
		|w-z|
		\le\frac{2r}{\lambda_m}
		<\frac{3r}{\lambda_m}.
		\]
		Since $z,w\in B(0,m)$,
		\eqref{eq:local-diffusion-distance-comparison} gives
		\[
		d_A(z,w)
		\le\frac{|w-z|}{\sqrt{\lambda_m}}
		<\frac{3r}{\lambda_m^{3/2}}.
		\]
		Thus $\operatorname{supp}f_u$ is contained in both
		prescribed balls, which proves the claim.
	\end{proof}
	Let $A$ be a local diffusion on $\R^n$. For each $m\in\mathbb N$, define
	\begin{equation}\label{eq:local-diffusion-truncation}
		A_m(x):=
		\begin{cases}
			A(x), & x\in B(0,m),\\
			I_n,  & x\in\R^n\setminus B(0,m).
		\end{cases}
	\end{equation}
	Then $A_m$ is a diffusion on $\R^n$.
	\begin{lem}\label{lem:local-diffusion-truncation-A}
		For every $m\in\mathbb N$ and $z\in B(0,m)$, let $r_{z,m}$
		be as in Lemma~\ref{lem:coordinate-distance-localization-A}.
		Then, for every $0<r<r_{z,m}$ and all $x,y\in B(z,r)$,
		\begin{equation}\label{eq:local-diffusion-truncation-distance}
			d_A(x,y)=d_{A_m}(x,y).
		\end{equation}
		Consequently,
		\[
		\left.\mathcal H^n_{d_A}\right|_{B(0,m)}
		=
		\left.\mathcal H^n_{d_{A_m}}\right|_{B(0,m)},
		\]
		and, for every $u\in\lip_{\loc}(\R^n)$,
		\[
		\lip_{d_A}u(x)=\lip_{d_{A_m}}u(x)
		\qquad\text{for almost every }x\in B(0,m).
		\]
	\end{lem}
	\begin{proof}
		Fix $m\in\mathbb N$ and $z\in B(0,m)$.
		It suffices to prove \eqref{eq:local-diffusion-truncation-distance}.
		Fix $0<r<r_{z,m}$ and $x,y\in B(z,r)$.
		Since $r<\lambda_m^2(m-|z|)/4$ and $0<\lambda_m\le1$, we have
		\[
		\frac{3r}{\lambda_m}
		\le\frac{4r}{\lambda_m^2}
		<m-|z|,
		\]
		and hence
		\[
		B\left(z,\frac{3r}{\lambda_m}\right)\subset B(0,m).
		\]
		Since $A_m=A$ on $B(0,m)$, every
		$f\in\lip_{\loc}(\R^n)$ with
		$\operatorname{supp}f\subset B(z,3r/\lambda_m)$ satisfies
		\[
		|\sqrt A\,Df|=|\sqrt{A_m}\,Df|
		\qquad\text{almost everywhere in }\R^n,
		\]
		because $Df=0$ almost everywhere outside $B(0,m)$.
		Applying \eqref{eq:coordinate-distance-localization-euclidean-ball-A}
		to $A$ and $A_m$ with the same ellipticity constant $\lambda_m$
		on $B(0,m)$, we obtain
		\[
		\begin{aligned}
			d_A(x,y)
			&=\sup\bigl\{|f(x)-f(y)|: f\in\operatorname{Lip}_{\mathrm{loc}}(\R^n),
			\operatorname{supp}f\subset B(z,3r/\lambda_m),
			|\sqrt A\,Df|\le1\ \text{a.e.}\bigr\}\\
			&=\sup\bigl\{|f(x)-f(y)|: f\in\operatorname{Lip}_{\mathrm{loc}}(\R^n),
			\operatorname{supp}f\subset B(z,3r/\lambda_m),
			|\sqrt{A_m}\,Df|\le1\ \text{a.e.}\bigr\}\\
			&=d_{A_m}(x,y).
		\end{aligned}
		\]
	\end{proof}
	\begin{rem}\label{rem:local-diffusion-truncation}\rm
		Let $A$ be a local diffusion on $\R^n$, and let $A_m$ be the
		diffusion equal to $A$ on $B(0,m)$ and to $I_n$ outside $B(0,m)$.
		
		\smallskip
		\noindent
		\textup{(i)} Fix $u\in\lip_{\loc}(\R^n)$. Then
		\[
		\lip_{d_A}u=|\sqrt A\,Du|
		\qquad\text{almost everywhere in }\R^n
		\]
		if and only if, for every $m\in\mathbb N$,
		\[
		\lip_{d_{A_m}}u=|\sqrt{A_m}\,Du|
		\qquad\text{almost everywhere in }\R^n.
		\]
		
		\smallskip
		\noindent
		\textup{(ii)} We have
		$\mathcal H^n_{d_A}=\sqrt{\det A^{-1}}\,\mathcal L^n$
		if and only if
		$\mathcal H^n_{d_{A_m}}=\sqrt{\det A_m^{-1}}\,\mathcal L^n$
		for every $m\in\mathbb N$.
		
		\smallskip
		\noindent
		\textup{(iii)} Each of conditions \textup{(iii)}, \textup{(iv)},
		and \textup{(v)} of Theorem~\ref{thm:1.3} holds for $A$ if and
		only if that same condition holds for $A_m$ for every $m\in\mathbb N$.
	\end{rem}
	Applying Theorem~\ref{thm:1.3} to each $A_m$ and using
	Remark~\ref{rem:local-diffusion-truncation}, we obtain the following
	corollary.
	
	\begin{cor}\label{cor:local-diffusion-equivalence}
		Let $A$ be a local diffusion on $\R^n$. Then conditions
		\textup{(i)}--\textup{(v)} of Theorem~\ref{thm:1.3} are equivalent.
	\end{cor}
	Since both \cite[Theorems~1 and~2]{ksz} and
	\cite[Theorem~1.4(ii)]{Zhong2026} allow locally uniformly elliptic
	coefficients, Corollary~\ref{cor:local-diffusion-equivalence} yields
	the following extension of Corollary~1.4.
	
	\begin{cor}\label{cor:local-diffusion-sufficient-conditions}
		Let $A$ be a local diffusion on $\R^n$.
		If $n=1$, or if $n\ge2$ and $A$ is weakly upper semicontinuous,
		or if $n\ge2$ and $A^{-1}\in W^{1,p}_{\loc}(\R^n)$ for some $p>n-1$,
		then conditions~\textup{(i)}--\textup{(v)} of Theorem~\ref{thm:1.3}
		hold for $A$.
	\end{cor}

	\section{Proof of Theorem~\ref{thm:1.1}}
	
	\begin{proof}[Proof of Theorem~\ref{thm:1.1},
		\textup{(i)} $\Leftrightarrow$ \textup{(ii)}]
		By Remark~\ref{rem:coordinate-diffusions}, it suffices to show
		that, for each $\alpha\in\Lambda$,
		$
		\mathcal H^n_{d_{g_\alpha}}
		=\sqrt{\det g_\alpha}\,\mathcal L^n
		$
		holds if and only if, for every $u\in\lip_{\loc}(\R^n)$,
		\[
		\lip_{d_{g_\alpha}}u=|g_\alpha^{-1/2}Du|
		\qquad\text{almost everywhere in }\R^n.
		\]
		
		For each $\alpha\in\Lambda$, the matrix field $g_\alpha^{-1}$
		is a local diffusion on $\R^n$. The desired equivalence follows
		from Corollary~\ref{cor:local-diffusion-equivalence} applied to
		$g_\alpha^{-1}$, with condition~\textup{(i)} in its locally
		Lipschitz formulation.
	\end{proof}

	\begin{proof}[Proof of \textup{(i)} $\Leftrightarrow$ \textup{(iii)}
		in Theorem~\ref{thm:1.1}]
		By Remark~\ref{rem:coordinate-diffusions}\,\textup{(i)}
		and Lemma~\ref{lem:curve-speed-localization}, it suffices to show
		that, for each $\alpha\in\Lambda$, the locally Lipschitz formulation
		of condition~\textup{(i)} of Theorem~\ref{thm:1.3} is equivalent
		to condition~\textup{(v)} of the same theorem for $g_\alpha^{-1}$.
		
		For each $\alpha\in\Lambda$, the matrix field $g_\alpha^{-1}$
		is a local diffusion on $\R^n$. The desired equivalence follows
		from Corollary~\ref{cor:local-diffusion-equivalence} applied
		to $g_\alpha^{-1}$.
	\end{proof}
	
	\begin{proof}[Proof of the final assertion of Theorem~\ref{thm:1.1}]
		When $n\ge2$, we use a smooth atlas for the given compatible
		smooth structure. Fix $\alpha\in\Lambda$. The matrix field
		$g_\alpha^{-1}$ is a local diffusion on $\R^n$. If $n=1$, we
		apply Corollary~4.13 directly to $g_\alpha^{-1}$. If $n\ge2$
		and $g$ is weakly lower semicontinuous, then $g_\alpha^{-1}$
		is weakly upper semicontinuous, so the same corollary applies.
		In either case, for every $u\in\lip_{\loc}(\R^n)$,
		\[
		\lip_{d_{g_\alpha}}u=|g_\alpha^{-1/2}Du|
		\qquad\text{almost everywhere in }\R^n.
		\]
		Since $\alpha$ was arbitrary, Remark~\ref{rem:coordinate-diffusions}\,
		\textup{(i)} yields condition~\textup{(i)} on $M$.
		
		If $n\ge2$ and $g\in W^{1,p}_{\loc}(M)$ for some $p>n-1$,
		condition~\textup{(i)} follows directly from
		Zhong~\cite[Theorem~1.4\textup{(ii)}]{Zhong2026}.
		By the equivalences proved above, \textup{(i)}--\textup{(iii)} hold
		in all three cases, and $(M,d_g,g)$ is a quasi-Riemannian manifold.
	\end{proof}
	\section{Appendix}
	
	We recall the geometric framework used in the introduction;
	see \cite{Teleman1983,DeCeccoPalmieri1991,Norris1997}.
	\subsection{Lipschitz manifold  and measurable Riemannian metric }
	
	Let $M$ be a  connected locally compact Hausdorff topological space.
	Equip $M$ with a  Lipschitz structure, that is,
	a countable family  $\{(U_\alpha,\phi_\alpha)\}_{\alpha\in \Lambda }$ of atlas such that
	\begin{enumerate}
		\item [(i)] $M=\cup_{\alpha\in \Lambda }U_\alpha $,
		\item  [(ii)] For each $\alpha\in \Lambda $, $U_\alpha$ is open and connected subset of $M$,  $\phi_\alpha:U_\alpha\to\R^n$ is homeomorphism,
		\item [(iii)] If $U_\alpha\cap U_\beta\ne\emptyset$, the transition map \(
		\phi_\beta\circ\phi_\alpha^{-1}:
		\phi_\alpha(U_\alpha\cap U_\beta)
		\longrightarrow
		\phi_\beta(U_\alpha\cap U_\beta)
		\)
		and its inverse are locally Lipschitz with respect to Euclidean distance.
	\end{enumerate}
	
	For $p\in M$, write $\Lambda(p):=\{\alpha\in\Lambda:p\in U_\alpha\}$.
	
	Recall that a function $f$ is local Lipschitz a domain $U\subset\R^n$,
	if for any $V\Subset U$,  $$|f(x)-f(y)|\le C_V(f)|x-y|\quad \forall x,y\in V.$$
	By  Rademacher's theorem,  $f$ is differentiable almost everywhere on $U$.
	Therefore, the above transition map
	$ \phi_\beta\circ\phi_\alpha^{-1}$  are differentiable almost all $x\in \phi_\alpha(U_\alpha\cap U_\beta)$.
	At such a point \(x\), write \(J_{\alpha\beta}(x)=D(\phi_\beta\circ\phi_\alpha^{-1})(x)\). Note that \(J_{\alpha\beta}(x)^{-1}=J_{\beta\alpha}\bigl((\phi_\beta\circ\phi_\alpha^{-1})(x)\bigr)\) almost everywhere.

	Denote by $M^\prime$ the collection of all $p\in M$ so that  $\phi_\beta\circ\phi_\alpha^{-1}$  is differentiable at $\phi_\alpha(p)$ whenever $p\in U_\beta\cap U_\alpha$.
	Observe that $\mathcal L^n(\phi_\alpha(U_\alpha\setminus M^\prime) )=0$ for each $\alpha\in\Lambda$.
	At such $p$, we say that
	$v=\{v_\alpha\}_{\alpha\in\Lambda(p)}\in T_pM$ if
	$v_\alpha\in\mathbb R^n$ and $v_\beta=J_{\alpha\beta}\bigl(\phi_\alpha(p)\bigr)v_\alpha$.
	Denote by $\lip_{\loc}((a,b);M)$ as all local Lipschitz curve $\gamma:(a,b)\to M$, that is,
	for any $\alpha\in\Lambda$  and any open subinterval $(c,d) \subset \gamma^{-1}(U_\alpha)$,
	the map $\phi_\alpha\circ\gamma|_{(c,d)}:(c,d)\to \R^n$ is local Lipschitz.
	Moreover, $\gamma$ is called differentiable at a point $t\in (a,b)$, if
	$\gamma(t)\in M^\prime$, and for some (and hence all) $\alpha\in\Lambda(\gamma(t))$ and
	some sufficiently small $\epsilon_\alpha >0$,
	$\gamma_\alpha=\phi_\alpha\circ\gamma|_{(t-\epsilon_\alpha,t+\epsilon_\alpha)}$ is differentiable at $t$.
	At such a $t$, the derivative of $\gamma$ is
	$\dot\gamma(t):=\{\dot\gamma_\alpha(t)\}_{\alpha\in\Lambda(\gamma(t))}
	\in T_{\gamma(t)}M$.
	On the other hand,  given any $p\in M^\prime$ and $v\in T_pM$, we will find a locally Lipschitz curve$\gamma:(a,b)\to M$ with $\gamma(0)=p$ and $\dot \gamma(0)=v$.
	Fix an $\alpha\in\Lambda(p)$ and write $\gamma_\alpha(t)=\phi_\alpha(p)+ tv_\alpha$.
	Define $\gamma=\phi_\alpha^{-1}\circ\gamma_\alpha$.  It is easy to see that
	$\gamma:(-\infty,\infty)\to M$ is  local Lipschitz and differentiable at $0$ with $\dot \gamma(0)=v$.
	
	We call $g=\{g_\alpha  \}_{\alpha\in\Lambda}$ is a measurable Riemannian metric  on $M$ if
	for each $\alpha$, $ g_\alpha$ is measurable map from $\R^n$
	to  ${\rm BL}^+(\R^n,\R^n)$,  and also, when $U_\beta\cap U_\alpha\ne\emptyset$,
	for almost all $x\in \phi_\alpha(U_\alpha\cap U_\beta)$ we have
	\begin{equation}\label{gtrans}
		g_\alpha(x)(\xi,\eta)
		= g_\beta\bigl((\phi_\beta\circ\phi_\alpha^{-1})(x)\bigr)
		\bigl(J_{\alpha\beta}(x)\xi,J_{\alpha\beta}(x)\eta\bigr)
		\qquad \forall\,\xi,\eta\in\mathbb R^n.
	\end{equation}
	Moreover, the metric $g$ is called locally uniformly elliptic if for each $\alpha$,
	$g_\alpha$ is locally uniformly elliptic in the sense that, for each $R>0$, there
	exists  $ \lambda_{\alpha,R} \in(0,1)$.
	\begin{equation}\label{ellip}
		\lambda_{\alpha,R} |\xi|^2\le g_\alpha(x)(\xi,\xi)\le \frac1{\lambda _{\alpha,R}}|\xi|^2\quad \forall \xi\in\R^n
		\quad  \mbox{for almost all $x\in B(0,R)$}
	\end{equation}
	One may further ask that $\lambda_{\alpha,R}$ is non increasing in $R$, and
	there exists a null set $E_\alpha\subset\R^n$ such that
	\eqref{ellip} holds with $x\in B(0,R)\setminus E_\alpha$ for all $R>0$.
	Denote by $M^{\prime\prime}$ the set of all $p\in M$
	such that, for every $\alpha,\beta\in\Lambda(p)$,
	\eqref{gtrans} holds at $\phi_\alpha(p)$.
	Note that $\mathcal L^n(\phi_\alpha(U_\alpha\setminus M^{\prime\prime}))=0$.
	Write $$M^\ast=M^\prime\cap M^{\prime\prime}\setminus \cup_{\alpha} \phi^{-1}_\alpha(E_\alpha).$$

	Given a measurable Riemannian metric $g=\{g_\alpha  \}_{\alpha\in\Lambda}$ on $M$, define the Riemannian volume measure $\mu_g$ on $M^n$ by
	\begin{align}\label{riem-vol}
		\mu_g|_{U_\alpha }= (\phi_\alpha )^\ast ( \sqrt{\det  g_{\alpha}(x) }  \mathcal L^n )
		\quad\mbox{on}\ U_\alpha
	\end{align}
	that is, its restriction $\mu_g$ in $U_\alpha$ is the pull-back of the measure
	$\sqrt{\det  g_{\alpha}(x) }  \mathcal L^n$ on $\R^n$ by $\phi_\alpha $.
	Here, and below where   no confusion arises, we  use the notion
	$g_{\alpha}(x)$ to denote the unique corresponding matrix $[g_{\alpha}(x)(e_i,e_j)]_{n\times n}$,
	and hence
	$ \det g_\alpha (x)$ denotes $\det [g_{\alpha}(x)(e_i,e_j)]_{n\times n}$.
	Recall that for almost all $x$, under the bilinear form/matrix $g_\alpha(x)$, the volume measure on $\R^n$
	is  $\sqrt{\det  g_{\alpha}(x)  } d\mathcal L^n.$
	Moreover, for almost every $x\in\phi_\alpha(U_\alpha\cap U_\beta)$,
	\[
	\sqrt{\det g_\beta\bigl((\phi_\beta\circ\phi_\alpha^{-1})(x)\bigr)}
	=
	\bigl|\det J_{\beta\alpha}\bigl((\phi_\beta\circ\phi_\alpha^{-1})(x)\bigr)\bigr|
	\sqrt{\det g_\alpha(x)}.
	\]
	Thus the above definition of $\mu_g$ is reasonable.

	Note that
	$\mu_g(M\setminus M^\ast)=0$.
	For any $p\in M^\ast$ define
	$g(p):T_pM\times T_pM\to\R$ by
	$$g(p)(v,u)= g_\alpha(\phi_\alpha (p))( v_\alpha,u_\alpha)\quad v,u\in T_pM.$$
	This is reasonable since when $p\in U_\alpha\cap U_\beta$, one has
	$$g_\alpha(\phi_\alpha (p))( v_\alpha,u_\alpha)= g_\beta (\phi_\beta (p))( v_\beta,u_\beta),$$
	The bilinear form
	$g(p):T_pM\times T_pM\to\R$ is a positive definite bilinear form, and  the map $p\to g_p$ is measurable.

	A function $f$ belongs to $\operatorname{Lip}_{\mathrm{loc}}(M)$
	if for each $\alpha$, $f_\alpha:=f\circ\phi_\alpha^{-1}$ is locally Lipschitz in $ \R^n$.
	Rademacher's theorem and the chain rule give
	\begin{equation}\label{eq:differential-coordinate-change}
		Df_\beta\bigl((\phi_\beta\circ\phi_\alpha^{-1})(x)\bigr)
		=
		J_{\alpha\beta}(x)^{-\mathsf T}Df_\alpha(x)
		\qquad\text{for a.e. }x\in\phi_\alpha(U_\alpha\cap U_\beta).
	\end{equation}
	Thanks to this, for almost all
	$p\in M^\prime$, define $df(p):T_pM\to\R$  by
	\[
	df_p(v):=df_\alpha(\phi_\alpha(p))(v_\alpha)
	=\langle Df_\alpha(\phi_\alpha(p)),v_\alpha\rangle
	\quad \forall\,v=\{v_\alpha\}_{\alpha\in\Lambda(p)}\in T_pM,
	\]
	where $p\in U_\alpha$.
	Indeed, using $v_\beta=J_{\alpha\beta}(x)v_\alpha$ and
	\eqref{eq:differential-coordinate-change}, we obtain
	for almost every $x\in\phi_\alpha(U_\alpha\cap U_\beta)$
	\[
	\begin{aligned}
		\left\langle
		Df_\beta\bigl((\phi_\beta\circ\phi_\alpha^{-1})(x)\bigr),
		v_\beta
		\right\rangle
		&=
		\left\langle
		J_{\alpha\beta}(x)^{-\mathsf T}Df_\alpha(x),
		J_{\alpha\beta}(x)v_\alpha
		\right\rangle\\
		&=
		\left\langle
		Df_\alpha(x),
		J_{\alpha\beta}(x)^{-1}J_{\alpha\beta}(x)v_\alpha
		\right\rangle\\
		&=
		\langle Df_\alpha(x),v_\alpha\rangle.
	\end{aligned}
	\]
	Denote by $T^\prime_p M$ as the collection of all $df(p)$ as the cotangent
	space at $p$.  	 %
	Observe that, at $p\in M^\prime$, the tangent space    $T_pM=(d\phi_\alpha(p))^{-1}\R^n$ whenever $p\in U_\alpha$.

	For almost all $p\in M^\ast$, the gradient $\nabla_g f(p)\in T_pM$ is the unique vector $\xi$ satisfying
	\[
	g(p)(\xi,v)=df(v) \quad\forall v\in T_pM
	\]
	Set $x=\phi_\alpha(p)$,
	we rewrite  the  above relation as
	\[
	g_\alpha(x)((\nabla_g f(p))_\alpha ,v_\alpha)
	=
	\langle Df_\alpha(x),v_\alpha\rangle
	\qquad\text{for all }v_\alpha\in\mathbb R^n.
	\]
	Thus
	\[
	(\nabla_g f(p))_\alpha =[g_\alpha(x) (e_i,e_j)]_{1\le i,j\le n}^{-1}Df_\alpha(x)= [g_\alpha(x)]^{-1}Df_\alpha(x),
	\]
	where we view
	$$ g_\alpha(x)(\xi,\eta)=\langle   [g_\alpha(x) (e_i,e_j)]_{1\le i,j\le n}\xi, \eta\rangle=
	\langle   g_\alpha(x)  \xi, \eta\rangle.$$
	Define $g^{-1}=\{g^{-1}_\alpha\}$ so that
	$$g^{-1}_\alpha(x)(\xi,\eta)= \langle   [g_\alpha(x) (e_i,e_j)]_{1\le i,j\le n}^{-1}\xi, \eta\rangle= \langle [ g_\alpha(x)]^{-1}\xi,\eta\rangle \ \quad\forall \xi,\eta\in\R^n. $$
	
	Below, for $f\in\lip_\loc(M)$ and almost all $p\in M$, write
	$$|\nabla_g f|_g^2(p)= g(p)\bigl(\nabla_g f(p),\nabla_g f(p)\bigr).$$
	Observe that
	\begin{equation}\label{eq:coordinate-gradient-norm}
		\begin{aligned}
			|\nabla_g f|_g^2(p)
			&=g_\alpha(x)\bigl(
			(\nabla_g f(p))_\alpha,
			(\nabla_g f(p))_\alpha\bigr)\\
			&=\left\langle
			g_\alpha(x)
			(\nabla_g f(p))_\alpha,
			(\nabla_g f(p))_\alpha
			\right\rangle\\
			&=\left\langle
			Df_\alpha(x),
			[ g_\alpha(x) ]^{-1}
			Df_\alpha(x)
			\right\rangle\\
			&= g^{-1}_\alpha(x)
			\bigl(Df_\alpha(x),Df_\alpha(x)\bigr).
		\end{aligned}
	\end{equation}
	If $g$ is locally uniformly elliptic, then so is $g^{-1}$.
	Indeed, \eqref{ellip} holds for both $g_\alpha$ and $g_\alpha^{-1}$
	with the same $\lambda_{\alpha,R}$.
	
	\subsection{Riemannian distance and Lipschitz functions}
	
	Let $M$ be a Lipschitz manifold and $g$ be a locally uniformly elliptic,
	measurable Riemannian metric on $M$.
	The Riemannian distance $d_g$ on $M$ determined by $g$ is
	\begin{equation}\label{eq:manifold-intrinsic-distance}
		d_g(p,q):=\sup\left\{
		|u(p)-u(q)|:
		u\in\operatorname{Lip}_{\mathrm{loc}}(M),\
		|\nabla_g u|_g\le1\ \text{a.e.}
		\right\}.
	\end{equation}
	
	\begin{lem}\label{lem:local-coordinate-distance-comparison}
		For every $\alpha\in\Lambda$ and every $R>0$,
		we have
		\begin{equation}\label{eq:local-coordinate-distance-comparison}
			\sqrt{\lambda_{\alpha,3R}}|x-y|
			\le
			d_g\bigl(\phi_\alpha^{-1}(x),\phi_\alpha^{-1}(y)\bigr)
			\le
			\frac{|x-y|}{\sqrt{\lambda_{\alpha,R}}}
			\qquad x,y\in B(0,R).
		\end{equation}
	\end{lem}
	\begin{proof}
		Let $\alpha\in\Lambda$ and $R>0$. Given any $x,y\in B(0,R)$, write
		$p=\phi_\alpha^{-1}(x)$ and $q=\phi_\alpha^{-1}(y)$.
		
		First we prove the second inequality in
		\eqref{eq:local-coordinate-distance-comparison}.
		It suffices to prove
		$$|u_\alpha(x)-u_\alpha(y)|
		=|u(p)-u(q)|\le \frac{|x-y|}{\sqrt{\lambda_{\alpha,R}}}$$
		for all
		$u\in\lip_\loc(M)$ with $|\nabla_g u|_g\le1$ almost everywhere.
		Since $B(0,R)$ is convex, we only need to prove that
		$$|Du_\alpha(z)|\le \frac1{\sqrt{\lambda_{\alpha,R}}}$$
		for almost all $z\in B(0,R)$.\par
		This follows since for almost all $z\in B(0,R)$ where
		$|\nabla_g u|_g(\phi_\alpha^{-1}(z))\le1$,
		\eqref{eq:coordinate-gradient-norm} implies
		$$	1
		\ge |\nabla_g u|_g^2\bigl(\phi_\alpha^{-1}(z)\bigr)
		=\left\langle
		Du_\alpha(z),
		[g_\alpha(z)]^{-1}Du_\alpha(z)
		\right\rangle
		\ge \lambda_{\alpha,R}|Du_\alpha(z)|^2.$$
		To see the first inequality in
		\eqref{eq:local-coordinate-distance-comparison}, set
		$$u_\alpha(z)=\max\{|y-x|-|z-x|,0\}
		\quad\forall z\in\mathbb R^n.$$
		Then $u_\alpha$ is a Lipschitz function with compact support
		in $B(0,3R)$, $|Du_\alpha|\le1$ almost everywhere in
		$\mathbb R^n$, and
		$$|x-y|=u_\alpha(x)-u_\alpha(y).$$
		Note that the function $u=u_\alpha\circ\phi_\alpha$ on
		$U_\alpha$, extended by zero on $M\setminus U_\alpha$,
		belongs to $\lip_{\loc}(M)$.
		Indeed, fix $\beta\in\Lambda$ and set $u_\beta=u\circ\phi_\beta^{-1}$.
		On $\phi_\beta(U_\alpha\cap U_\beta)$, we have
		\[
		u_\beta=u_\alpha\circ(\phi_\alpha\circ\phi_\beta^{-1}),
		\]
		so $u_\beta$ is locally Lipschitz there. Since $u$ has compact
		support in $U_\alpha$, $u_\beta$ vanishes in an open neighbourhood
		of each point outside $\phi_\beta(U_\alpha\cap U_\beta)$.
		Hence $u_\beta$ is locally Lipschitz on $\R^n$.
		Moreover, by \eqref{eq:coordinate-gradient-norm} and the lower
		ellipticity bound, for almost every $z\in B(0,3R)$,
		
		$$	|\nabla_g u|_g^2\bigl(\phi_\alpha^{-1}(z)\bigr)
		=
		\bigl([g_\alpha(z)]^{-1}Du_\alpha(z),
		Du_\alpha(z)\bigr)
		\le \frac1{\lambda_{\alpha,3R}}|Du_\alpha(z)|^2
		\le \frac1{\lambda_{\alpha,3R}}.$$
		
		Outside $\phi_\alpha^{-1}(B(0,3R))$, the gradient of $u$
		vanishes almost everywhere.
		Thus
		$$
		d_g(p,q)
		\ge \sqrt{\lambda_{\alpha,3R}}\,|u(p)-u(q)|
		=\sqrt{\lambda_{\alpha,3R}}\,
		|u_\alpha(y)-u_\alpha(x)|
		=\sqrt{\lambda_{\alpha,3R}}\,|x-y|.
		$$
	\end{proof}
	
	Denote by $\operatorname{Lip}_\loc (M,d_g)$ as the collection of all $u\in C^0(M)$
	such that,  for any compact subset  $K$ of $M$, we have
	$$|u(p)-u(q)|\le C_K(u) d_g(p,q)\quad \forall p,q\in K,$$
	where $C_K(u)$ is a constant.
	
	\begin{lem}\label{lem:manifold-locally-lipschitz}
		We have
		\(
		\operatorname{Lip}_{\mathrm{loc}}(M)
		=
		\operatorname{Lip}_{\mathrm{loc}}(M,d_g).
		\)
	\end{lem}
	\begin{proof}
		First, we prove $\operatorname{Lip}_{\mathrm{loc}}(M)\subset \lip_{\loc}(M,d_g)$.
		Let $f\in\operatorname{Lip}_{\mathrm{loc}}(M)$.
		For each $\alpha\in\Lambda$,
		$f_\alpha=f\circ\phi_\alpha^{-1}$ is locally Lipschitz
		and hence continuous on $\mathbb R^n$.
		Since $\phi_\alpha$ is a homeomorphism,
		$f|_{U_\alpha}=f_\alpha\circ\phi_\alpha$ is continuous
		on $U_\alpha$.
		As $M=\cup_{\alpha\in \Lambda }U_\alpha $, it follows that $f$ is continuous on $M$.
		
		To see $f\in  \lip_{\loc}(M,d_g)$,  we first show that
		for all $ p\in M$, there is a $r>0$ such that
		$$|f(q^\prime)-f(q)| \le C(f,p,r)d_g(q,q^\prime)\quad\forall q,q^\prime\in B_{d_g}(p,r).$$
		Take $\alpha\in \Lambda$ such that
		$p\in U_\alpha$. Note that $x=\phi_\alpha(p)\in \R^n$ and $R=2|x|+1$.
		Choosing $r=\sqrt{\lambda_{\alpha,3R}}R/2$ we have $B_{d_g}(p,r)\subset \phi_\alpha^{-1}(B(0,R))$.
		For any $q,q^\prime\in B_{d_g}(p,r)$ we have
		$$|f(q)-f(q^\prime)|=|f_\alpha  (\phi_\alpha(q))-f_\alpha ( \phi_\alpha(q^\prime))|\le C
		|\phi_\alpha(q)-\phi_\alpha(q^\prime)|\le \frac{C}{\sqrt{\lambda_{\alpha,3R}}}d_g(q,q^\prime).$$

		Next for any compact subset $K \subset M$, we can find finite $\{p_i\}_{i=1}^N$
		such that
		\[
		K\subset \bigcup_{i=1}^N B_{d_g}(p_i,r_i/2).
		\]
		For any $q,q^\prime\in K$, if $d_g(q,q^\prime)< \frac12\min_{1\le i\le N} r_i$,
		then $q,q^\prime\in  B_{d_g}(p_i,r_i)$ for some $i$
		and hence $$|f(q^\prime)-f(q)| \le C(f,p_i,r_i)d_g(q,q^\prime).$$
		If $d_g(q,q^\prime)\ge \frac12\min r_i$, we have
		$$
		|f(q)-f(q')|
		\le 2\sup_{s\in K}|f(s)|
		\le
		\frac{4\sup_{s\in K}|f(s)|}
		{\min_{1\le i\le N}r_i}\,d_g(q,q').
		$$
		Thus
		\[
		|f(q)-f(q')|\le C_K(f)d_g(q,q'),
		\qquad \forall q,q'\in K.
		\]

		On the other hand, let
		$f\in\operatorname{Lip}_{\mathrm{loc}}(M,d_g)$.
		To get $f\in\operatorname{Lip}_{\mathrm{loc}}(M)$, it suffices to show $f_\alpha\in \lip_\loc(\R^n)$.
		For each $\alpha\in\Lambda$ and $R>1$, the set
		$K_{\alpha,R}:=\phi_\alpha^{-1}(\overline B(0,R))$
		is compact.
		By Lemma~\ref{lem:local-coordinate-distance-comparison},
		\[
		\begin{aligned}
			|f_\alpha(x)-f_\alpha(y)|&=|f(\phi_\alpha^{-1}(x))-f(\phi_\alpha^{-1}(y))|\\
			&\le C_{K_{\alpha,R}}(f)\,
			d_g\bigl(\phi_\alpha^{-1}(x),\phi_\alpha^{-1}(y)\bigr)\\
			&\le\frac{C_{K_{\alpha,R}}(f)}{\sqrt{\lambda_{\alpha,R}}} |x-y|,
			\qquad \forall x,y\in B(0,R),
		\end{aligned}
		\]
		that is, $f_\alpha\in\lip(B(0,R))$. Since $R>1$ was arbitrary,
		$f_\alpha\in\lip_{\loc}(\R^n)$, as desired.
	\end{proof}
	
	The pointwise Lipschitz constant  is defined by
	\[
	\operatorname{Lip}_{d_g}f(p)
	:=
	\limsup_{\substack{q\to p\\q\ne p}}
	\frac{|f(q)-f(p)|}{d_g(p,q)}.
	\]

	\begin{lem}\label{lem:gradient-slope-comparison}
		Given any compact set $K\subset M$, there exists
		a constant $L_K\ge1$ such that, for every
		$f\in\operatorname{Lip}_{\mathrm{loc}}(M)$,
		\begin{equation}\label{eLipg}
			L_K^{-1}\operatorname{Lip}_{d_g}f(p)
			\le |\nabla_g f|_g(p)%
			\le
			L_K\operatorname{Lip}_{d_g}f(p)\quad \mbox{for $\mu_g$-almost all $p\in K$.}
		\end{equation}
		
	\end{lem}
	\begin{proof}
		Let $f\in\operatorname{Lip}_{\mathrm{loc}}(M)$. We first show that for each $\alpha\in\Lambda$ and $R>1$,
		\begin{equation}\label{eq:local-gradient-slope-comparison}
			\sqrt{\lambda_{\alpha,R}\lambda_{\alpha,3R}}\,
			\operatorname{Lip}_{d_g}f(p)
			\le |\nabla_g f|_g(p)
			\le
			\lambda_{\alpha,R}^{-1}\operatorname{Lip}_{d_g}f(p).
		\end{equation}
		for $\mu_g$-almost every
		$p\in\phi_\alpha^{-1}(B(0,R))$. By Rademacher's theorem, $f_\alpha$ is differentiable
		almost everywhere.
		Fix a differentiability point $x\in B(0,R)$ of $f_\alpha$ such that
		$p:=\phi_\alpha^{-1}(x)\in M^\ast$.
		For every $y\in B(0,R)$ with $y\ne x$,
		Lemma~\ref{lem:local-coordinate-distance-comparison} gives
		\[
		\sqrt{\lambda_{\alpha,R}}\,
		\frac{|f_\alpha(y)-f_\alpha(x)|}{|y-x|}
		\le
		\frac{|f_\alpha(y)-f_\alpha(x)|}{
			d_g\bigl(\phi_\alpha^{-1}(x),\phi_\alpha^{-1}(y)\bigr)
		}
		\le
		\frac{1}{\sqrt{\lambda_{\alpha,3R}}}\,
		\frac{|f_\alpha(y)-f_\alpha(x)|}{|y-x|}.
		\]
		Since $\phi_\alpha^{-1}(B(0,R))$ is an open neighbourhood of $p$,
		taking upper limits as $y\to x$ gives
		\begin{equation}\label{eq:coordinate-slope-comparison}
			\sqrt{\lambda_{\alpha,R}}\,|Df_\alpha(x)|
			\le \operatorname{Lip}_{d_g}f(p)
			\le \frac{|Df_\alpha(x)|}{\sqrt{\lambda_{\alpha,3R}}}.
		\end{equation}
		On the other hand, by \eqref{eq:coordinate-gradient-norm} and ellipticity of $g_\alpha$,
		\[
		\sqrt{\lambda_{\alpha,R}}\,|Df_\alpha(x)|
		\le |\nabla_g f|_g(p)=
		\left[
		(g^{-1})_\alpha(x)
		\bigl(Df_\alpha(x),Df_\alpha(x)\bigr)
		\right]^{1/2}
		\le
		\frac{|Df_\alpha(x)|}{\sqrt{\lambda_{\alpha,R}}}.
		\]
		Combining this and \eqref{eq:coordinate-slope-comparison}, we obtain
		\eqref{eq:local-gradient-slope-comparison}.
		
		Next, let $K\subset M$ be any compact set.
		Since
		$$M=\bigcup_\alpha U_\alpha=\bigcup_\alpha\bigcup_{k=2}^{\infty}\phi_\alpha^{-1}(B(0,k)),$$
		by compactness one has $K\subset\bigcup_{j=1}^N\phi_{\alpha_j}^{-1}(B(0,R_j))$
		for some $\alpha_j$.
		Taking
		\[
		L_K:=\max_{1\le j\le N}
		\left\{
		\lambda_{\alpha_j,R_j}^{-1},
		\bigl(\lambda_{\alpha_j,R_j}
		\lambda_{\alpha_j,3R_j}\bigr)^{-1/2}
		\right\},
		\]
		thanks to \eqref{eq:local-gradient-slope-comparison} we obtain \eqref{eLipg}
		for $\mu_g$-almost all $p\in K$.
	\end{proof}
	
	We denote by $\operatorname{Lip}(M,d_g)$ the space of all functions
	$f:M\to\mathbb R$ such that
	\[
	\|f\|_{\lip(M,d_g)}
	:=\sup_{\substack{p,q\in M\\p\ne q}}
	\frac{|f(p)-f(q)|}{d_g(p,q)}<\infty.
	\]
	By Lemma~\ref{lem:manifold-locally-lipschitz}, $\operatorname{Lip}(M,d_g)\subset\operatorname{Lip}_{\mathrm{loc}}(M,d_g)=\operatorname{Lip}_{\mathrm{loc}}(M)$.
	
	\subsection{From charts to Lipschitz manifolds}
	
	For each $\alpha\in\Lambda$, $g_\alpha$ is
	a locally uniformly elliptic symmetric bilinear form (measurable Riemannian metric) on $\R^n$.
	The Riemannian distance $d_{g_\alpha}$ on $\R^n$   is
	\begin{equation}\label{eq:coordinate-intrinsic-distance}
		d_{g_\alpha}(x,y):=\sup\left\{
		|u(y)-u(x)|:
		u\in\operatorname{Lip}_{\mathrm{loc}}(\R^n),
		\ |\nabla_{g_\alpha}u|_{g_\alpha}\le1\ \text{a.e.}
		\right\}.
	\end{equation}
	Recall that
	\[
	\nabla_{g_\alpha}u(x)
	=[g_\alpha(x)(e_i,e_j)]_{1\le i,j\le n}^{-1}Du(x)
	=g_\alpha(x)^{-1}Du(x),
	\]
	and for any $u\in\lip_\loc(\R^n)$, one has
	$$
	|\nabla_{g_\alpha } u |_{g_\alpha}(x)
	=
	\left\langle
	[g_\alpha (x)(e_i,e_j)]_{1\le i,j\le n}^{-1}Du(x),
	Du(x)
	\right\rangle^{1/2}
	=\bigl(g_\alpha^{-1}(x)(Du(x),Du(x))\bigr)^{1/2}
	$$
	for almost all $x\in\R^n$.
	Moreover, the Riemannian volume measure on $\R^n$ is given by
	$\mu_{g_\alpha}=\sqrt{\det g_\alpha}\,\mathcal L^n$.
	Observe that
	\begin{align}\label{Riem-vol}
		\mu_{g  }|_{U_\alpha}=\phi_\alpha^\ast\mu_{g_\alpha}.
	\end{align}

	\begin{lem}\label{lem:chart-distance-localization}
		For every $\alpha\in\Lambda$ and every $p\in U_\alpha$,
		there exists $r_{\alpha,p}>0$ such that
		$B_{d_g}(p,r_{\alpha,p})\subset U_\alpha$ and
		\[
		d_g(q,q')
		=
		d_{g_\alpha}\bigl(\phi_\alpha(q),\phi_\alpha(q')\bigr),
		\qquad q,q'\in B_{d_g}(p,r_{\alpha,p}).
		\]
	\end{lem}
	
	\begin{proof}
		Fix $\alpha\in\Lambda$ and $p\in U_\alpha$, and set
		$x =\phi_\alpha(p)$.
		
		First, we observe that
		\begin{equation}\label{dgle}
			d_g(q,q')
			\le d_{g_\alpha}\bigl(\phi_\alpha(q),\phi_\alpha(q')\bigr),
			\qquad q,q'\in U_\alpha.
		\end{equation}
		Indeed, if $f\in\operatorname{Lip}_{\mathrm{loc}}(M)$
		satisfies $|\nabla_g f|_g\le1$ almost everywhere, then
		$f_\alpha=f\circ\phi_\alpha^{-1}$ belongs to
		$\operatorname{Lip}_{\mathrm{loc}}(\mathbb R^n)$ and,
		by \eqref{eq:coordinate-gradient-norm},
		\[
		\langle g_\alpha^{-1 }(z)Df_\alpha(z),Df_\alpha(z)\rangle = |\nabla_g f|_g^2(\phi^{-1}_\alpha(z))
		\le1
		\qquad\text{for almost all }\ z\in \mathbb R^n.
		\]
		By the definition of $d_{g_\alpha}$, one has
		\[
		|f(q)-f(q')|
		=
		|f_\alpha(\phi_\alpha(q))-f_\alpha(\phi_\alpha(q'))|
		\le
		d_{g_\alpha}\bigl(\phi_\alpha(q),\phi_\alpha(q')\bigr),
		\qquad q,q'\in U_\alpha.
		\]
		The inequality \eqref{dgle} follows by taking the supremum over all such $f$.
		
		Below we find   $r_{\alpha,p}>0$  so that
		$B_{d_g}(p,r_{\alpha,p})\subset U _\alpha$ and
		\begin{equation}\label{dgge}
			d_g(q,q')
			\ge d_{g_\alpha}\bigl(\phi_\alpha(q),\phi_\alpha(q')\bigr),
			\qquad q,q'\in B_{d_g}(p,r_{\alpha,p}).
		\end{equation}
		We claim that  there exists  $0<r_{\alpha,p}<\dist_{d_g}(p,\partial U_\alpha)$  so that
		for any given
		$u\in\operatorname{Lip}_{\mathrm{loc}}(\mathbb R^n)$
		with
		$
		|g_\alpha^{-1/2}Du|\le1$ almost everywhere in $\R^n$,
		there exists $f_u\in\operatorname{Lip}_{\mathrm{loc}}(M)$
		with
		\(
		|\nabla_g f_u|_g\le1\)
		almost everywhere in $M$ such that
		\[
		f_u=u\circ\phi_\alpha
		\quad\text{on }B_{d_g}(p,r_{\alpha,p}).
		\]
		Assume this claim holds for the moment.
		For any $q,q'\in B_{d_g}(p,r_{\alpha,p})$,
		the definition of $d_g$ then gives
		\begin{align*}
			d_{g_\alpha}(\phi_\alpha (q),\phi_\alpha(q^\prime) )
			&=\sup\{ |u(\phi_\alpha(q'))-u(\phi_\alpha(q))|| u\in\operatorname{Lip}_{\mathrm{loc}}(\mathbb R^n),
			|g_\alpha^{-1/2}Du|\le1\ a.\,e.\}\\
			&=  \sup\{ |f_u( q' )-f_u (q) || u\in\operatorname{Lip}_{\mathrm{loc}}(\mathbb R^n),
			|g_\alpha^{-1/2}Du|\le1\ a.\,e.\}\\
			&\le   \sup\{ |f ( q' )-f  (q) || f \in\operatorname{Lip}_{\mathrm{loc}}( M ),
			|\nabla_gf |_g\le1\ a.\,e.\}\\
			&\le d_g(q,q')
		\end{align*}
		as desired.

		To prove the above claim, we choose $R>2|x|$ and set
		\[
		h_\alpha(z)=\sqrt{\lambda_{\alpha, R}}\,
		\max\left\{  R-|x|  -|z-x|,0\right\}
		\qquad\forall z\in\mathbb R^n.
		\]
		Note that if $|z|> R$,
		then
		$$\mbox{$|z-x|\ge |z|-|x|>R-|x|$ and hence
			$  R-|x|  -|z-x|\le 0 $, }$$
		which implies that $h_\alpha(z)=0$.
		Therefore  $h_\alpha$ is supported
		in $\overline B(0,R)$.
		It is obvious that  $h_\alpha\in \lip(\R^n)$ and $|Dh_\alpha|\le\sqrt{\lambda_{\alpha, R}}$
		almost everywhere in $\mathbb R^n$.
		
		Next, define the function $h=h_\alpha\circ\phi_\alpha$ on
		$U_\alpha$, and $h=0$ on $M\setminus U_\alpha$.
		Then $h\in \lip_{\loc}(M)$ compactly   supported  in $U_\alpha $.
		Indeed, for any $\beta\in\Lambda$ with
		$U_\beta\cap U_\alpha\ne\emptyset$,
		the function
		\[
		h_\beta=h\circ\phi_\beta^{-1}
		=h_\alpha\circ\phi_\alpha\circ\phi_\beta^{-1}
		\]
		is locally Lipschitz on
		$\R^n$. By \eqref{eq:coordinate-gradient-norm} and
		ellipticity, for almost every $z\in B(0,R)$,
		$$
		|\nabla_g h|_g^2\bigl(\phi_\alpha^{-1}(z)\bigr)
		=\bigl\langle [g_\alpha(z)]^{-1}Dh_\alpha(z),Dh_\alpha(z)\bigr\rangle
		\le \frac1{\lambda_{\alpha,R}}|Dh_\alpha(z)|^2
		\le1.
		$$
		Since $h$ is supported in $\phi_\alpha^{-1}(\overline B(0,R))$,
		$|\nabla_gh|_g=0$ almost everywhere in $M\setminus \phi_\alpha^{-1}(B(0,R)).$
		Thus the definition of $d_g$ gives
		\[
		|h(p)-h(q)|\le d_g(p,q),
		\qquad q\in M.
		\]
		
		Set
		$$
		r_{\alpha,p}
		:=\frac{\lambda_{\alpha,R}}{2}h(p)
		=\frac{\lambda_{\alpha,R}}{2}h_\alpha(x )
		=\frac{\lambda_{\alpha,R}^{3/2}}{2}(R-|x |)>0.
		$$
		For every $q\in B_{d_g}(p,r_{\alpha,p})$,
		\begin{equation}\label{eq:h-lower-bound}
			h(q)\ge h(p)-d_g(p,q)
			>h(p)-r_{\alpha,p}
			\ge\frac{h(p)}2>0,
		\end{equation}
		that is, $B_{d_g}(p,r_{\alpha,p})$ is contained in the support of $h$,
		and hence contained in $U_\alpha$.
		
		Given
		$u\in\operatorname{Lip}_{\mathrm{loc}}(\mathbb R^n)$
		with
		$
		|g_\alpha^{-1/2}Du|\le1$ almost everywhere in $\R^n$,
		We define
		\[
		(f_u)_\alpha(z):=
		u(x )+
		\max\bigl\{-h_\alpha(z),
		\min\{u(z)-u(x ),h_\alpha(z)\}\bigr\},
		\qquad z\in\mathbb R^n.
		\]
		Then $(f_u)_\alpha$ is locally Lipschitz in $\R^n$ and
		$
		-h_\alpha \le (f_u)_\alpha-u(x)\le h_\alpha $, which implies
		\[
		\operatorname{supp}((f_u)_\alpha-u(x))
		\subset\operatorname{supp}h_\alpha
		\subseteq \overline B(0,R).
		\]
		
		Define  the function $f_u=(f_u)_\alpha\circ\phi_\alpha$ on
		$U_\alpha$, $f_u=u(x)$ on
		$M\setminus U_\alpha$.
		Then   $f_u\in \lip_{\loc}(M)$ and
		$f_u-u(x)$ is supported in
		$\phi_\alpha^{-1}(\bar B(0,R))\subset U_\alpha$.
		Indeed, for any $\beta\in\Lambda$ with
		$U_\beta\cap U_\alpha\ne\emptyset$,
		the function
		\[
		(f_u)_\beta=f_u\circ\phi_\beta^{-1}
		=(f_u)_\alpha\circ\phi_\alpha\circ\phi_\beta^{-1}
		\]
		is locally Lipschitz on $\R^n$.
		Moreover, $D(f_u)_\alpha$ agrees almost everywhere with one of
		$Du$, $Dh_\alpha$, and $-Dh_\alpha$.
		By \eqref{eq:coordinate-gradient-norm}, the assumption on
		$u$, and the gradient bound for $h$, for almost every
		$z\in B(0,R)$,
		\begin{align*}
			|\nabla_g f_u|_g^2\bigl(\phi_\alpha^{-1}(z)\bigr)
			&=
			\bigl([g_\alpha(z)]^{-1}D(f_u)_\alpha(z),D(f_u)_\alpha(z)\bigr)\\
			&\le
			\max\left\{
			|g_\alpha(z)^{-1/2}Du(z)|^2,
			|g_\alpha(z)^{-1/2}Dh_\alpha(z)|^2
			\right\}
			\le1.
		\end{align*}
		Thus
		$
		|\nabla_g f_u|_g\le1
		\qquad\text{almost everywhere on }M.
		$

		To see that $f_u =u\circ\phi_\alpha$ on
		$B_{d_g}(p,r_{\alpha,p})$, fix
		$q\in B_{d_g}(p,r_{\alpha,p})$ and write
		$z=\phi_\alpha(q)$.
		By \eqref{eq:h-lower-bound}, $h(q)>h(p)/2>0$.
		The definition of $h$ gives
		\[
		\sqrt{\lambda_{\alpha,R}}\,|z-x|
		=h_\alpha(x)-h_\alpha(z)
		=h(p)-h(q)
		\le d_g(p,q).
		\]
		On the other hand, by ellipticity and the assumption on $u$,
		$|Du|\le\lambda_{\alpha,R}^{-1/2}$
		almost everywhere on $B(0,R)$.
		Since $B(0,R)$ is convex,
		\[
		\begin{aligned}
			|u(z)-u(x)|
			&\le\frac{|z-x|}{\sqrt{\lambda_{\alpha,R}}}
			\le\frac{d_g(p,q)}{\lambda_{\alpha,R}}<\frac{r_{\alpha,p}}{\lambda_{\alpha,R}}
			=\frac{h(p)}2<h(q)=h_\alpha(z).
		\end{aligned}
		\]
		Thus the definition of $f_u$ gives
		\[
		f_u(q)=(f_u)_\alpha(z)=u(x)+u(z)-u(x)=u(\phi_\alpha(q)).
		\]
	\end{proof}

	\begin{lem}\label{cor:chart-slope-localization}
		Given any  $f\in\operatorname{Lip}_{\mathrm{loc}}(M)$
		and  $\alpha\in \Lambda$, we have
		\begin{equation}\label{eq:chart-slope-identification}
			\operatorname{Lip}_{d_g}f\bigl(\phi_\alpha^{-1}(x)\bigr)
			=
			\operatorname{Lip}_{d_{g_\alpha}}f_\alpha(x)\quad
			\mbox{for almost all }\ x\in\R^n
		\end{equation}
	\end{lem}
	\begin{proof}
		Fix $\alpha\in\Lambda$ and $x\in\mathbb R^n$, and set
		$p=\phi_\alpha^{-1}(x)$.
		By Lemma~\ref{lem:chart-distance-localization}, there exists
		$r_{\alpha,p}>0$ such that
		$B_{d_g}(p,r_{\alpha,p})\subset U_\alpha$ and
		\[
		d_g\bigl(\phi_\alpha^{-1}(x),\phi_\alpha^{-1}(y)\bigr)
		=d_{g_\alpha}(x,y),
		\qquad
		\phi_\alpha^{-1}(y)\in B_{d_g}(p,r_{\alpha,p}).
		\]
		Therefore,
		\[
		\begin{aligned}
			\operatorname{Lip}_{d_g}f\bigl(\phi_\alpha^{-1}(x)\bigr)
			&=\limsup_{\substack{y\to x\\y\ne x}}
			\frac{
				\bigl|f(\phi_\alpha^{-1}(y))-f(\phi_\alpha^{-1}(x))\bigr|
			}{
				d_g\bigl(\phi_\alpha^{-1}(x),\phi_\alpha^{-1}(y)\bigr)
			}\\
			&=\limsup_{\substack{y\to x\\y\ne x}}
			\frac{|f_\alpha(y)-f_\alpha(x)|}{d_{g_\alpha}(x,y)} =\operatorname{Lip}_{d_{g_\alpha}}f_\alpha(x)
		\end{aligned}
		\]
		as desired.
	\end{proof}

	\begin{lem}\label{lem:coordinate-slope-equivalence}
		The following statements are equivalent:
		\begin{enumerate}
			\item[(i)]
			For every $f\in\operatorname{Lip}(M,d_g)$,
			\[
			\operatorname{Lip}_{d_g}f=|\nabla_gf|_g
			\qquad \mu_g\text{-almost everywhere on }M.
			\]
			
			\item[(ii)]
			For every $\alpha\in\Lambda$ and every
			$u\in\operatorname{Lip}_{\mathrm{loc}}(\mathbb R^n)$,
			\[
			\operatorname{Lip}_{d_{g_\alpha}}u
			=  | \nabla_{g_\alpha} u|_{g_\alpha }
			\qquad\text{almost everywhere in }\mathbb R^n.
			\]
		\end{enumerate}
	\end{lem}
	
	\begin{proof}
		\noindent
		\emph{\textup{(i)} $\Longrightarrow$ \textup{(ii)}.}
		Given any $\alpha\in\Lambda$,
		$u\in\operatorname{Lip}_{\mathrm{loc}}(\mathbb R^n)$,
		and $m\in\mathbb N$.
		To apply condition~\textup{(i)}, we first construct
		$f_u\in\operatorname{Lip}(M,d_g)$ such that
		\[
		f_u=u\circ\phi_\alpha
		\quad\text{on }
		\phi_\alpha^{-1}(\overline B(0,m)).
		\]
		
		Since $u$ is Lipschitz on $\overline B(0,m)$,
		there exists $L>0$ such that
		\[
		|u(x)-u(y)|\le L|x-y|
		\qquad \forall \ x,y\in\overline B(0,m).
		\]
		Applying Lemma~\ref{lem:local-coordinate-distance-comparison}
		with $R=2m$, we obtain
		\[
		\sqrt{\lambda_{\alpha,6m}}\,
		|\phi_\alpha(q)-\phi_\alpha(q')|
		\le d_g(q,q')\qquad \forall \
		q,q'\in\phi_\alpha^{-1}(\overline B(0,m)).
		\]
		Consequently,
		\[
		\begin{aligned}
			|u\circ\phi_\alpha(q) -u\circ\phi_\alpha(q') |
			&\le L|\phi_\alpha(q)-\phi_\alpha(q')| \le
			\frac{L}{\sqrt{\lambda_{\alpha,6m}}}\,d_g(q,q')\qquad \forall \
			q,q'\in\phi_\alpha^{-1}(\overline B(0,m)).
		\end{aligned}
		\]
		Denote by $f_u\in \lip(M,d_g)$ as the
		McShane's extension of $u\circ\phi_\alpha$ in $\phi_\alpha^{-1}(\overline B(0,m))$;
		see  \cite[Theorem~1]{McShane1934}.
		
		Next, since $(f_u)_\alpha=u$ on $B(0,m)$,
		Lemma~\ref{cor:chart-slope-localization},
		condition~\textup{(i)}, and
		\eqref{eq:coordinate-gradient-norm} give
		\begin{equation}\label{eq:coordinate-slope-extension}
			\begin{aligned}
				\operatorname{Lip}_{d_{g_\alpha}}u(x)
				&=
				\operatorname{Lip}_{d_g}f_u
				\bigl(\phi_\alpha^{-1}(x)\bigr) =
				|\nabla_gf_u|_g
				\bigl(\phi_\alpha^{-1}(x)\bigr)=|\nabla_{g_\alpha}u|_{g_\alpha}(x)
			\end{aligned}
		\end{equation}
		for almost all $x\in B(0,m)$.
		Since $\mathbb R^n=\bigcup_{m=1}^{\infty}B(0,m)$,
		\eqref{eq:coordinate-slope-extension} holds almost
		everywhere in $\mathbb R^n$.
		Since $\alpha$ and $u$ were arbitrary,
		condition~\textup{(ii)} follows.
		
		\medskip
		\noindent
		\emph{\textup{(ii)} $\Longrightarrow$ \textup{(i)}.}
		Fix $f\in\operatorname{Lip}(M,d_g)$.
		By Lemma~\ref{lem:manifold-locally-lipschitz},
		$f_\alpha\in\operatorname{Lip}_{\mathrm{loc}}(\mathbb R^n)$
		for every $\alpha\in\Lambda$.
		Applying \textup{(ii)} to $f_\alpha$ and using
		Lemma~\ref{cor:chart-slope-localization}
		and \eqref{eq:coordinate-gradient-norm}, we obtain
		\[
		\begin{aligned}
			\operatorname{Lip}_{d_g}f
			\bigl(\phi_\alpha^{-1}(x)\bigr)
			&=\operatorname{Lip}_{d_{g_\alpha}}f_\alpha(x) =\bigl| \nabla_{g_\alpha }f_\alpha\bigr|_{g_{\alpha}} (x)=|\nabla_gf|_g\bigl(\phi_\alpha^{-1}(x)\bigr)
		\end{aligned}
		\]
		for almost every $x\in\mathbb R^n$.
		This gives
		\[
		\operatorname{Lip}_{d_g}f=|\nabla_gf|_g
		\qquad \mu_g\text{-almost everywhere on }U_\alpha.
		\]
		Since $M=\bigcup_\alpha U_\alpha$,
		this identity holds $\mu_g$-almost everywhere on $M$.
	\end{proof}

	Denote by $\mathcal H^n_{d_g}$ the normalized
	$n$-dimensional Hausdorff measure on $M$, that is, for any $F\subset M$,
	
	\[
	\mathcal H^n_{d_g}(F)
	:=
	\lim_{\eta\downarrow0} \mathcal H^n_{d_g,\eta}(F),
	\]
	where
	\[
	\mathcal H^n_{d_g,\eta}(F)
	:=\inf
	\left\{
	\sum_{j=1}^{\infty}
	\frac{\alpha(n)}{2^n}
	\bigl[\operatorname{diam}_{d_g}V_j\bigr]^n
	\,\middle|\,
	\begin{array}{l}
		F\subset\displaystyle\bigcup_{j=1}^{\infty}V_j,\  V_j\subset M,\
		\operatorname{diam}_{d_g}V_j<\eta
	\end{array}
	\right\},
	\]
	where $\alpha(n)$ is the volume of the unit Euclidean ball in
	$\mathbb R^n$ and
	$\operatorname{diam}_{d_g}V=\sup_{x,y\in V}d_g(x,y)$.

	\begin{lem}\label{lem:chart-hausdorff-localization}
		For every $\alpha\in\Lambda$, we have
		\(
		\left.\mathcal H^n_{d_g}\right|_{U_\alpha}
		=
		(\phi_\alpha)^*\mathcal H^n_{d_{g_\alpha}},
		\)
		that is, for every $F\subset U_\alpha$,
		\begin{equation}\label{eq:chart-hausdorff-identification}
			\mathcal H^n_{d_g}(F)
			=
			\mathcal H^n_{d_{g_\alpha}}\bigl(\phi_\alpha(F)\bigr).
		\end{equation}
	\end{lem}
	\begin{proof}
		Fix $\alpha\in\Lambda$.
		By Lemma~\ref{lem:chart-distance-localization} and the second
		countability of $M$, there are $\{p_j\}_{j\in\nn}\subset U_\alpha$
		and $\{r_j>0\}_{j\in\nn}$
		such that
		\(
		U_\alpha=\bigcup_{j=1}^{\infty}B_{d_g}(p_j,r_j)
		\)
		and, for every $j\ge1$,
		\[
		d_g(q,q')
		=
		d_{g_\alpha}\bigl(\phi_\alpha(q),\phi_\alpha(q')\bigr) \quad\forall
		q,q'\in B_{d_g}(p_j,r_j).
		\]
		
		For any $E\subset B_{d_g}(p_j,r_j)$,  observe that
		\begin{equation}\label{eq:local-chart-hausdorff-identification}
			\mathcal H^n_{d_g}(E)		=
			\mathcal H^n_{d_{g_\alpha}}\bigl(\phi_\alpha(E)\bigr).
		\end{equation}
		Indeed,   $\mathcal H^n_{d_g}(E)$ remains unchanged if the covering sets
		in its definition consist of subsets of $B_{d_g}(p_j,r_j)$.
		Similarly, $\mathcal H^n_{d_{g_\alpha} }(\phi_\alpha(E))$ also remains unchanged if the covering sets
		in its definition consist of subsets of $\phi_\alpha( B_{d_g}(p_j,r_j))$.
		Moreover, observe that $\{V_i\subset B_{d_g}(p_j,r_j)\}$ is  a covering   of $E$
		if and only if $\{\phi_\alpha (V_i)\subset \phi_\alpha( B_{d_g}(p_j,r_j))\}$  is a covering of
		$\phi_\alpha (E)$, and that $\diam_{d_g}V_i=\diam_{d_{g_\alpha}}\phi_\alpha(V_i)$ for each $i$.
		From these, \eqref{eq:local-chart-hausdorff-identification} follows.

		Next define
		\[
		P_1:=B_{d_g}(p_1,r_1),
		\qquad
		P_j:=B_{d_g}(p_j,r_j)
		\setminus\bigcup_{i<j}B_{d_g}(p_i,r_i),
		\quad j\ge2.
		\]
		The sets $\{P_j\}_{j\in\mathbb N}$ form a partition of $U_\alpha$,
		with $P_j\subset B_{d_g}(p_j,r_j)$,
		and $\{\phi_\alpha(P_j)\}_{j\in\mathbb N}$ form a partition
		of $\phi_\alpha(U_\alpha)$.
		
		For any $F\subset U_\alpha$, applying
		\eqref{eq:local-chart-hausdorff-identification}
		to $F\cap P_j$ and using additivity, we obtain
		\[
		\begin{aligned}
			\mathcal H^n_{d_g}(F)
			&=\sum_{j=1}^{\infty}\mathcal H^n_{d_g}(F\cap P_j)
			=\sum_{j=1}^{\infty}\mathcal H^n_{d_{g_\alpha}}
			\bigl(\phi_\alpha(F\cap P_j)\bigr)\\
			&=\sum_{j=1}^{\infty}\mathcal H^n_{d_{g_\alpha}}
			\bigl(\phi_\alpha(F)\cap\phi_\alpha(P_j)\bigr)
			=\mathcal H^n_{d_{g_\alpha}}\bigl(\phi_\alpha(F)\bigr)
		\end{aligned}
		\]
		as desired.
	\end{proof}
	\begin{lem}\label{lem:coordinate-volume-equivalence}
		The following statements are equivalent:
		\begin{enumerate}
			\item[(i)]
			$\mathcal H^n_{d_g}=\mu_g$ as Borel measures on $M$.
			\item[(ii)]
			For every $\alpha\in\Lambda$,
			$\mathcal H^n_{d_{g_\alpha}}
			= \mu_{g_\alpha}$ 		as Borel measures on $\mathbb R^n$.
		\end{enumerate}
	\end{lem}
	
	\begin{proof} Observe that
		$\mathcal H^n_{d_g}=\mu_g$ if and only if
		$\mathcal H^n_{d_g}|_{U_\alpha}=\mu_g|_{U_\alpha}$ for all $\alpha\in\Lambda$.
		Since
		\[
		\mu_{g  }|_{U_\alpha}=\phi_\alpha^\ast\mu_{g_\alpha}\ \text{and} \
		\left.\mathcal H^n_{d_g}\right|_{U_\alpha}
		=
		(\phi_\alpha)^*\mathcal H^n_{d_{g_\alpha}},
		\]
		we further know that
		$\mathcal H^n_{d_g}=\mu_g$  if and only if $\mathcal H^n_{d_{g_\alpha}}
		= \mu_{g_\alpha}$ for each $\alpha\in\Lambda$.
	\end{proof}

	\begin{rem}\label{rem:coordinate-diffusions}\rm
		For each $\alpha\in\Lambda$, the matrix field $g_\alpha^{-1}$
		is a local diffusion on $\R^n$ with intrinsic distance $d_{g_\alpha}$.
		
		\smallskip
		\noindent
		\textup{(i)} By Lemma~\ref{lem:coordinate-slope-equivalence},
		condition~\textup{(i)} of Theorem~\ref{thm:1.1} holds if and only if,
		for every $\alpha\in\Lambda$ and every $u\in\lip_{\loc}(\R^n)$,
		\[
		\lip_{d_{g_\alpha}}u
		=
		|g_\alpha^{-1/2}Du|
		\qquad\text{almost everywhere in }\R^n.
		\]
		
		\smallskip
		\noindent
		\textup{(ii)} By Lemma~\ref{lem:coordinate-volume-equivalence},
		condition~\textup{(ii)} of Theorem~\ref{thm:1.1} holds if and only if,
		for every $\alpha\in\Lambda$,
		\[
		\mathcal H^n_{d_{g_\alpha}}
		=
		\sqrt{\det g_\alpha}\,\mathcal L^n
		\qquad\text{as Borel measures on }\R^n.
		\]
	\end{rem}
	
	\begin{lem}\label{lem:curve-speed-localization}
		Condition~\textup{(iii)} of Theorem~\ref{thm:1.1} holds
		if and only if condition~\textup{(v)} of Theorem~\ref{thm:1.3}
		holds for the local diffusion $g_\alpha^{-1}$ for every
		$\alpha\in\Lambda$.
	\end{lem}
	\begin{proof}
		Assume first that condition~\textup{(iii)} of
		Theorem~\ref{thm:1.1} holds. Choose a set $G\subset M^\ast$ of full $\mu_g$-measure such that,
		for every $p\in G$, \eqref{eq:manifold-curve-speed} holds for every
		Lipschitz curve $\gamma:(-\varepsilon,\varepsilon)\to(M,d_g)$
		with $\gamma(0)=p$ that is differentiable at $0$.
		
		Fix $\alpha\in\Lambda$.. By \eqref{riem-vol},
		$\phi_\alpha(G\cap U_\alpha)$ has full Lebesgue measure in $\R^n$.
		It suffices to prove that, for every $x\in\phi_\alpha(G\cap U_\alpha)$
		and every Lipschitz curve $\sigma:(-\varepsilon,\varepsilon)\to\R^n$
		with $\sigma(0)=x$ that is differentiable at $0$, we have
		\[
		\lim_{t\to0}\frac{d_{g_\alpha}(\sigma(t),x)}{|t|}
		=
		\bigl|\sqrt{g_\alpha(x)}\,\dot\sigma(0)\bigr|.
		\]
		
		Fix such $x$ and $\sigma$, and set $p=\phi_\alpha^{-1}(x)$ and
		$\gamma=\phi_\alpha^{-1}\circ\sigma$. Then $\gamma(0)=p\in G$.
		Choose $R>|x|$ and $0<\delta<\varepsilon$ such that
		$\sigma((-\delta,\delta))\subset B(0,R)$.
		By \eqref{eq:local-coordinate-distance-comparison}, for all
		$s,t\in(-\delta,\delta)$, we have
		\[
		d_g\bigl(\gamma(s),\gamma(t)\bigr)
		\le \frac{|\sigma(s)-\sigma(t)|}{\sqrt{\lambda_{\alpha,R}}}
		\le \frac{\lip(\sigma)}{\sqrt{\lambda_{\alpha,R}}}\,|s-t|.
		\]
		Thus $\gamma:(-\delta,\delta)\to(M,d_g)$ is Lipschitz.
		Since $p\in M^\ast$ and $\phi_\alpha\circ\gamma=\sigma$ is
		differentiable at $0$, $\gamma$ is differentiable at $0$ with
		$(\dot\gamma(0))_\alpha=\dot\sigma(0)$.
		
		By Lemma~\ref{lem:chart-distance-localization}, we have
		$d_{g_\alpha}(\sigma(t),x)=d_g(\gamma(t),p)$
		for all sufficiently small $|t|$. Applying \eqref{eq:manifold-curve-speed} to $\gamma$
		at $p\in G$, we obtain
		\[
		\lim_{t\to0}\frac{d_{g_\alpha}(\sigma(t),x)}{|t|}
		=
		\lim_{t\to0}\frac{d_g(\gamma(t),p)}{|t|}
		=
		|\dot\gamma(0)|_{g(p)}
		=
		\bigl|\sqrt{g_\alpha(x)}\,\dot\sigma(0)\bigr|.
		\]
		
		Conversely, assume that condition~\textup{(v)} of
		Theorem~\ref{thm:1.3} holds for $g_\alpha^{-1}$ for every
		$\alpha\in\Lambda$. For each $\alpha$, choose a Lebesgue-null set
		$E_\alpha\subset\R^n$ such that, for every $x\in\R^n\setminus E_\alpha$,
		\eqref{eq:diffusion-curve-speed} holds with $A=g_\alpha^{-1}$ for every
		Lipschitz curve $\sigma:(-\varepsilon,\varepsilon)\to\R^n$
		with $\sigma(0)=x$ that is differentiable at $0$. Set
		\[
		G:=M^\ast\setminus
		\bigcup_{\alpha\in\Lambda}\phi_\alpha^{-1}(E_\alpha).
		\]
		By \eqref{riem-vol}, each $\phi_\alpha^{-1}(E_\alpha)$ is
		$\mu_g$-null. Since the atlas is countable and
		$\mu_g(M\setminus M^\ast)=0$, we have $\mu_g(M\setminus G)=0$.
		
		It suffices to prove that, for every $p\in G$ and every Lipschitz
		curve $\gamma:(-\varepsilon,\varepsilon)\to(M,d_g)$ with
		$\gamma(0)=p$ that is differentiable at $0$, we have
		\[
		\lim_{t\to0}\frac{d_g(\gamma(t),p)}{|t|}
		=
		|\dot\gamma(0)|_{g(p)}.
		\]
		
		Fix such $p$ and $\gamma$. Choose $\alpha\in\Lambda(p)$ and set
		$x=\phi_\alpha(p)$. Then $x\notin E_\alpha$. Choose $R>|x|$ and
		$0<\delta<\varepsilon$ such that
		$\gamma((-\delta,\delta))\subset\phi_\alpha^{-1}(B(0,R))$,
		and set $\sigma=\phi_\alpha\circ\gamma$ on $(-\delta,\delta)$.
		By \eqref{eq:local-coordinate-distance-comparison}, for all
		$s,t\in(-\delta,\delta)$, we have
		\[
		|\sigma(s)-\sigma(t)|
		\le \frac{d_g(\gamma(s),\gamma(t))}{\sqrt{\lambda_{\alpha,3R}}}
		\le \frac{\lip(\gamma)}{\sqrt{\lambda_{\alpha,3R}}}\,|s-t|.
		\]
		Thus $\sigma:(-\delta,\delta)\to\R^n$ is Lipschitz.
		Since $\gamma$ is differentiable at $0$, its coordinate curve
		$\sigma$ is differentiable at $0$ with
		$\dot\sigma(0)=(\dot\gamma(0))_\alpha$.
		
		By Lemma~\ref{lem:chart-distance-localization}, we have
		$d_g(\gamma(t),p)=d_{g_\alpha}(\sigma(t),x)$ for all sufficiently
		small $|t|$. Applying \eqref{eq:diffusion-curve-speed} to $\sigma$
		at $x\notin E_\alpha$ with $A=g_\alpha^{-1}$, we obtain
		\[
		\lim_{t\to0}\frac{d_g(\gamma(t),p)}{|t|}
		=
		\lim_{t\to0}\frac{d_{g_\alpha}(\sigma(t),x)}{|t|}
		=
		\bigl|\sqrt{g_\alpha(x)}\,\dot\sigma(0)\bigr|
		=
		|\dot\gamma(0)|_{g(p)}.
		\]
		
	\end{proof}
	\subsection{Weak semicontinuity in smooth coordinates}
	\label{subsec:metric-weak-semicontinuity}
	Following \cite[p.~101]{ksz}, let $u:\R^n\to\R$ be measurable.
	We say that $u$ is \emph{weakly upper semicontinuous at $x\in\R^n$}
	if there exists $E\subset\R^n$ with $\mathcal L^n(E)=0$ such that
	\[
	u(x)\ge \limsup_{\substack{y\to x\\ y\in\R^n\setminus E}} u(y).
	\]
	We say that $u$ is \emph{weakly upper semicontinuous on $\R^n$}
	if it is weakly upper semicontinuous at almost every $x\in\R^n$.
	
	Similarly, we say that $u$ is \emph{weakly lower semicontinuous
		at $x\in\R^n$} if there exists $E\subset\R^n$ with $\mathcal L^n(E)=0$
	such that
	\[
	u(x)\le \liminf_{\substack{y\to x\\ y\in\R^n\setminus E}} u(y).
	\]
	We say that $u$ is \emph{weakly lower semicontinuous on $\R^n$}
	if it is weakly lower semicontinuous at almost every $x\in\R^n$.
	
	Now suppose that $M$ carries a compatible smooth structure, and
	choose a smooth atlas $\{(U_\alpha,\phi_\alpha)\}_{\alpha\in\Lambda}$
	with $\phi_\alpha(U_\alpha)=\R^n$ for each $\alpha$.
	
	\begin{defn}\label{def:metric-weak-semicontinuity}
		\normalfont
		We say that $g$ is \emph{weakly upper semicontinuous}
		(respectively, \emph{weakly lower semicontinuous}) if,
		for each $\alpha\in\Lambda$ and almost every $x\in\R^n$,
		the function $y\mapsto g_\alpha(y)(\xi,\xi)$ is weakly upper
		semicontinuous (respectively, weakly lower semicontinuous)
		at $x$ for every $\xi\in S^{n-1}$.
	\end{defn}
	
	\section*{Declaration of AI use}
	
	This series of papers grew out of Xiangyu Tang's undergraduate
	thesis, completed in 2025. In that work, it was proved without AI
	assistance that the uniform tangent property of the intrinsic
	distance implies the intrinsic Bourgain--Brezis--Mironescu (BBM)
	formula. We later recognized that the uniform tangent property
	is equivalent to the Rademacher property. This observation led
	us to ask whether the two conditions in De Giorgi's definition
	of a quasi-Riemannian manifold are equivalent. Two companion
	papers study intrinsic BBM formulas for diffusions~\cite{BBM}
	and Sobolev spaces on quasi-Riemannian manifolds~\cite{Sobolev}.
	
	In the present paper, we used OpenAI's ChatGPT and Codex
	to assist with technical arguments, particularly the upper
	density estimate in Lemma~\ref{lem:two-phase-upper-density}
	and the localization of intrinsic distances in
	Lemmas~\ref{lem:coordinate-distance-localization-A}
	and~\ref{lem:chart-distance-localization}.
	We also used these tools to edit the English, check references,
	and format the manuscript in \LaTeX{}. The authors reviewed and verified
	the mathematical arguments developed with the assistance
	of these tools and take full responsibility for the
	content of this paper.

\end{document}